\documentclass{amsart}
\usepackage[utf8]{inputenc}
\usepackage{graphicx,amssymb,amsmath,amsthm,wrapfig}
\usepackage{bm}
\graphicspath{{..}}
\usepackage{caption}
\usepackage{kotex}
\usepackage{subcaption}
\usepackage{float}
\usepackage{indentfirst}
\usepackage{cite}
\usepackage{cancel}
\usepackage{lipsum}
\usepackage{epstopdf}
\usepackage{epsfig}
\usepackage{enumitem}
\usepackage{xcolor}
\usepackage{hyperref}
\usepackage{algorithm}
\usepackage{algpseudocode}
\usepackage{booktabs}
\usepackage{multirow}
\usepackage{tabularx}
\usepackage{array}
\usepackage[left=1in,right=1in,top=1in,bottom=.8in]{geometry}
\usepackage[overload]{empheq}
\usepackage{soul}
\everymath{\displaystyle}
\newsavebox{\bigimage}

\makeatletter
\renewcommand\subsubsection{\@secnumfont}{\bfseries}%
\renewcommand\subsubsection{\@startsection{subsubsection}{3}
	\z@{.5\linespacing\@plus.7\linespacing}{-.5em}%
	{\normalfont\bfseries}}
\makeatother

\theoremstyle{plain}
\newtheorem{theorem}{Theorem}[section]
\newtheorem{lemma}[theorem]{Lemma}
\newtheorem{proposition}[theorem]{Proposition}

\theoremstyle{definition}

\newtheorem*{defi*}{Definition}
\theoremstyle{remark}

\theoremstyle{remark}

\usepackage{etoolbox}
\makeatletter
\let\alignts@preamble\align@preamble
\patchcmd{\alignts@preamble}{\displaystyle}{\textstyle}{}{}
\patchcmd{\alignts@preamble}{\displaystyle}{\textstyle}{}{}
\def\alignts{\let\align@preamble\alignts@preamble\start@align\@ne\st@rredfalse\m@ne}

\makeatother

\allowdisplaybreaks

\title[Residual-Guided Adaptive Collocation Sampling for Solving PDEs Using DFLM]
      {Residual-Guided Adaptive Collocation Sampling for Solving PDEs Using the Derivative-Free Loss Method}

\author[J. Yoon]{Jeongsik Yoon}
\address[JY]{Artificial Intelligence Graduate School, Ulsan National Institute of
Science and Technology, Ulsan 44919, Republic of Korea}
\email{jeongsik@unist.ac.kr}

\author[Y. Hwang]{Youngsik Hwang}
\address[YH]{Artificial Intelligence Graduate School, Ulsan National Institute of
Science and Technology, Ulsan 44919, Republic of Korea}
\email{hys3835@unist.ac.kr}

\author[J. Han]{Jihun Han$^{\dagger}$}
\address[JH]{Department of Mathematics and Statistics, University at Albany, State
University of New York, Albany, NY 12222, USA}
\email{jhan25@albany.edu}

\author[Y. Lee]{Yoonsang Lee$^{\dagger}$}
\address[YL]{Department of Mathematics, Dartmouth College, Hanover, NH 03755, USA}
\email{yoonsang.lee@dartmouth.edu}

\author[D.-Y. Lim]{Dong-Young Lim$^{\dagger}$}
\address[DL]{Department of Industrial Engineering and Artificial Intelligence Graduate
School, Ulsan National Institute of Science and Technology, Ulsan 44919, Republic of
Korea}
\email{dlim@unist.ac.kr}

\thanks{$^{\dagger}$Corresponding authors.}

\begin{document}

\begin{abstract}
The derivative-free loss method (DFLM) solves partial differential equations by training a neural network against stochastic martingale targets without explicitly differentiating the network in space.
Standard DFLM, however, resamples its collocation points uniformly over the domain, so localized solution features may receive only a small share of a finite collocation budget. 
We propose screened residual diffusion (SRD), an adaptive collocation strategy that uses the empirical martingale residual already available during DFLM training. 
SRD balances residual-guided exploitation with domain-wide exploration through three mechanisms.
First, the residual at a collocation point controls the scale of an unbiased candidate move, producing local refinement around high-residual regions while allowing broader exploration from low-residual locations. 
Second, the residual is reevaluated at each proposed location before the adaptive portion of the next collocation set is assigned, so allocation is based on the learning priority of the candidate rather than that of its departure point.
Third, the remaining collocation budget is allocated to uniform resampling to ensure residual-independent exploration.
Numerical experiments on a sharp-peak Poisson problem and an elliptic interface problem show that SRD consistently achieves lower mean relative $L^{2}$ errors than the other tested sampling settings.

\noindent{\it Keywords}: Derivative-Free Loss Method, Brownian motion, Adaptive Sampling, Screened Residual Diffusion
\end{abstract}

\maketitle
\tableofcontents

\section{Introduction}\label{intro}

Neural network-based partial differential equation (PDE) solvers provide a mesh-free alternative to conventional numerical methods by representing the solution with a neural network and enforcing the governing problem {at sampled points}. 
This formulation can offer greater flexibility in settings where mesh construction or refinement becomes difficult, such as problems with complex geometries, multiple spatial scales, or high-dimensional domains.  
A variety of neural network-based approaches have consequently been developed, including physics-informed neural networks (PINNs) \cite{raissi2019physics}, the Deep Galerkin Method \cite{sirignano2018dgm}, the Deep Ritz method \cite{yu2018deep}, Deep BSDE-based methods \cite{han2017deep, raissi2024forward}, and Neural Operator methods \cite{kovachki2023neural,li2020fourier,lu2019deeponet}, differing in their formulations and training objectives.

Among these approaches, stochastic representations provide a way to construct training objectives from simulated trajectories rather than directly enforcing the differential operator.
The derivative-free loss method (DFLM) is one of the neural network-based approach for solving partial differential equations through a stochastic representation of the solution \cite{han2026analysis, han2020derivative}.
DFLM trains the network to satisfy a martingale relation generated by stochastic walkers initialized at collocation points in the domain. 
The resulting training target is constructed from network evaluations along simulated trajectories without requiring spatial derivatives of the network, making DFLM potentially attractive for problems involving jump discontinuities in the solution or its spatial gradients, such as interface and shock problems.
This formulation has been developed and analyzed for a range of parabolic or elliptic and multiscale problems \cite{han2023neural, han2026analysis}.

While previous studies of DFLM have focused mainly on its formulation and analysis, the design of collocation sampling strategies for DFLM remains relatively underexplored. 
In its standard implementation, DFLM resamples the interior collocation points uniformly over the computational domain \cite{han2026analysis, han2020derivative}. 
Uniform sampling provides simple domain-wide coverage, but the resulting point distribution reflects spatial volume rather than variation in approximation difficulty. 
When the solution contains localized features, such as narrow peaks or interface neighborhoods, the regions requiring finer resolution may occupy only a small portion of the domain and consequently receive only a small fraction of a fixed collocation set. 
This suggests that the placement of collocation points, rather than uniform domain coverage alone, can be important for resolving spatially localized solution structures.

Residual-guided adaptive collocation has been extensively studied for physics-informed neural networks (PINNs), including residual-based refinement and resampling 
\cite{daw2022mitigating,gao2024failure, gao2023failure, jeong2026mitigating,tang2023pinns,wu2023comprehensive, gao2023active, jiao2024gaussian, lau2024pinnacle, hou2023enhancing, nabian2021efficient, toloubidokhti2024dats, wang20222, zeng2022adaptive}. 
These approaches typically use the pointwise strong-form PDE residual as the information guiding where collocation points should be placed or moved. 
Directly adopting such a criterion in DFLM, however, would require spatial differentiation of the network and would therefore work against the derivative-free formulation that motivates the method.
A notable exception is adaptive trajectories sampling (ATS), which constructs a derivative-free error indicator from simulated stochastic trajectories and has also been applied to DFLM \cite{chen2024adaptive}. 
However, ATS was developed as a general-purpose adaptive sampling framework applicable to several neural network-based PDE solvers, including PINNs, rather than being specifically tailored to the DFLM training procedure.
 
In this work, we propose screened residual diffusion (SRD), an adaptive collocation strategy specifically designed for DFLM that preserves its derivative-free character.
SRD uses the empirical martingale discrepancy already produced at each collocation point during the DFLM training step as an adaptive score, without introducing spatial differentiation of the network. 
The method combines three mechanisms. 
The residual at a current collocation point controls the scale of an unbiased candidate move, so that high-residual locations are explored more locally while low-residual locations undergo broader exploration. 
The residual is then reevaluated at each proposed location before the adaptive portion of the next collocation set is selected, ensuring that allocation is based on the candidate location itself rather than only on its departure point. 
The remaining collocation points are sampled uniformly, providing continued exploration of the computational domain.

The main contribution of this work is the resulting SRD sampling strategy for reallocating DFLM collocation points in problems with spatially localized solution structure. 
We evaluate the method on a peak problem and an interface problem, which represent two qualitatively different forms of localized approximation difficulty. 
In both cases, SRD achieves lower mean relative $L^2$ errors than the other tested sampling settings. 
We also provide, in Appendix~\ref{Appendix: Learning priority}, a supporting local analysis of the martingale residual used by the sampler and its relation to the underlying PDE defect. 
Ablation comparisons are included in the numerical experiments to help interpret the roles of the main design components of SRD.

The remainder of this paper is organized as follows. 
Section~\ref{sec:prelim} reviews the problem setting and DFLM.
Section~\ref{sec:srdu} introduces the proposed SRD collocation strategy and describes its residual-scaled candidate diffusion, post-move screening, and uniform resampling components. 
Section~\ref{sec:experiments} presents numerical experiments on the peak and elliptic interface problems, including ablation comparisons of the SRD components. 
Section~\ref{sec:conclusion} concludes the paper.

\section{Preliminaries}\label{sec:prelim}

\subsection{Problem setting and Feynman-Kac type formula}

We consider the second-order elliptic type of PDEs of an unknown function
$u:\Omega\to\mathbb{R}$:
\begin{equation}
       \frac{1}{2}\Delta u+V\cdot \nabla_{x}u-G=0,\; \textnormal{in} \; \Omega\subset \mathbb{R}^{k},
       \label{eq:elliptic_pdes}
\end{equation}
in which $V=V(x,u(x))\in \mathbb{R}^{k}$ and $G=G(x,u(x))\in\mathbb{R}$ represent
the advection velocity and the forcing term, respectively. By applying the
standard theory of It\^{o}'s lemma, we obtain the stochastic representation of the
solution of equation~\eqref{eq:elliptic_pdes} through the following lemma, which
is the Feynman-Kac type formula (see \cite{han2020derivative, han2026analysis}).

\begin{lemma}\label{lem:fk}
    The following are equivalent:
    \begin{itemize}
        \item $u$ is a solution of equation~\eqref{eq:elliptic_pdes}.
        \item the stochastic process $q(\Delta t;u,x, \{X_{s}\}_{0\leq s \leq \Delta t})\in\mathbb{R}$ defined as
        \begin{equation}
            q(\Delta t;u,x, \{X_{s}\}_{0\leq s \leq \Delta t}):=u(X_{\Delta t})-\int_{0}^{\Delta t} G(X_{s},u(X_{s}))\,ds,
            \label{eq:stochastic_q}
        \end{equation}
        where $X_{s}\in \mathbb{R}^{k}$ is a stochastic process governed by the SDE
        \begin{equation}
            dX_{s}=V(X_{s},u(X_{s}))\,ds+dW_{s},\; X_{0}=x,
            \label{eq:walker_sdes}
        \end{equation}
        satisfies the martingale property
        \begin{equation}
            \begin{split}
                u(x) & = q(0;u,x,X_{0})=\mathbb{E}[q(\Delta t;u,x, \{X_{s}\}_{0\leq s \leq \Delta t})|X_{0}=x] \\
                     & = \mathbb{E}\left[u(X_{\Delta t})-\int_{0}^{\Delta t} G(X_{s},u(X_{s}))\,ds \;\middle|\; X_{0}=x \right]
            \end{split}
            \label{eq:martingale}
        \end{equation}
        for $x\in\Omega$ and $\Delta t>0$.
    \end{itemize}
\end{lemma}

The martingale property~\eqref{eq:martingale} shows that the solution at a point
$x$ can be represented through its neighborhood statistics observed by the
stochastic process $X_{t}$ starting at $X_{0}=x$ during the time period
$[0,\Delta t]$. We note that the representation~\eqref{eq:martingale} holds for an
arbitrary time $\Delta t>0$ and any stopping time $\tau$ by the optional stopping
theorem. Furthermore, taking the exit time from the domain as the stopping time,
$\tau=\inf \{s:X_{s} \notin \Omega\}$, induces the well-known Feynman-Kac formula
for the PDE~\cite{han2026analysis}.

\subsection{Derivative-Free Loss Method}

The derivative-free loss method (DFLM) is motivated by the Feynman-Kac
formula~\cite{han2026analysis, han2020derivative}. DFLM trains a neural network $u(x;\theta)$ to
directly satisfy the point-to-neighborhood relationship~\eqref{eq:martingale}
across the domain, thereby recovering the PDE solution without any explicit
differentiation of the network with respect to the spatial variable. The
population loss is
\begin{equation}
    \begin{split}
        \mathcal{L}^{\Omega}(\theta)
        &= \mathbb{E}_{x\sim \mu(\Omega)}\bigl[|u(x;\theta)-\mathbb{E}[q(\Delta t;u,x, \{X_{s}\})|X_{0}=x]|^{2}\bigr] \\
        &= \mathbb{E}_{x\sim \mu(\Omega)} \left[ \left| u(x;\theta)- \mathbb{E}_{\{X_{s}\}}\left[u(X_{\Delta t})-\int_{0}^{\Delta t} G(X_{s},u(X_{s}))\,ds \;\middle|\; X_{0}=x \right] \right|^{2} \right],
    \end{split}
    \label{eq:martingale_population_loss}
\end{equation}
where the outer expectation is over the collocation (or center) point
$x\sim\mu(\Omega)$ and the inner expectation is over the stochastic path
$\{X_{s}\}$ started at $X_{0}=x$. To enhance the constraint on the boundary we add
\begin{equation}
    \mathcal{L}^{\partial\Omega}(\theta)=\mathbb{E}_{x\sim \nu(\partial\Omega)}\bigl[|u(x;\theta)-g(x)|^{2}\bigr]
    \label{eq:boundary_population_loss}
\end{equation}
so that the total loss is
$\mathcal{L}(\theta)=\mathcal{L}^{\Omega}(\theta)+\mathcal{L}^{\partial\Omega}(\theta)$.

To describe the empirical procedure, let $\{X_n^i\}_{i=1}^{N_c}$ denote the set of $N_c$ interior collocation points at the $n$-th iteration.
For each collocation point $X_n^i$, we launch $N_s$ stochastic walkers governed by~\eqref{eq:walker_sdes} over the time interval $[0,\Delta t]$.
We denote by $\{X_s^{(i,j)}\}_{0\le s\le\Delta t}$ the trajectory of the $j$-th walker starting from $X_n^i$, and by $X_n^{i,j}$ its terminal position at time $\Delta t$.
Here, the iteration index $n$ is omitted from the trajectory notation for simplicity.
In practice, following the numerical discretization in \cite{han2026analysis}, each trajectory is approximated using the Euler--Maruyama scheme with $m$ time steps of size $\delta t$, so that $\Delta t=m\delta t$.
The empirical interior loss is
\begin{equation}
\begin{split}
    \widetilde{\mathcal{L}}^{\Omega}_{n}(\theta)
    &= \frac{1}{N_{c}}\sum_{i=1}^{N_{c}} \left| u(X_{n}^{i};\theta)-
    \frac{1}{N_{s}}\sum_{j=1}^{N_{s}} \left[
    u(X_{n}^{i,j};\theta_{n-1})-
    \int_{0}^{\Delta t} G(X_{s}^{(i,j)},u(X_{s}^{(i,j)};\theta_{n-1}))\,ds
    \right] \right|^{2} \\
    &= \frac{1}{N_{c}}\sum_{i=1}^{N_{c}}
    \left|u(X_{n}^{i};\theta)-\hat{y}^{(n)}_{i}\right|^{2},
\end{split}
    \label{eq:martingale_empirical_loss}
\end{equation}
where
\begin{equation}
    \hat{y}^{(n)}_{i}
    := \frac{1}{N_{s}}\sum_{j=1}^{N_{s}} \left[
       u(X_{n}^{i,j};\theta_{n-1})
       -\int_{0}^{\Delta t} G\bigl(X_{s}^{(i,j)},u(X_{s}^{(i,j)};\theta_{n-1})\bigr)\,ds\right]
    \label{eq:empirical_target}
\end{equation}
is the empirical target evaluated via the walkers initialized at $X_{n}^{i}$.
In practice, the path integral in~\eqref{eq:empirical_target} is approximated using a left-endpoint Riemann sum along the Euler--Maruyama trajectory:
\begin{equation}
\int_0^{\Delta t}
G\bigl(X_s^{(i,j)},u(X_s^{(i,j)};\theta_{n-1})\bigr)\,ds
\approx
\delta t \sum_{\ell=0}^{m-1}
G\bigl(X_{\ell\delta t}^{(i,j)},
u(X_{\ell\delta t}^{(i,j)};\theta_{n-1})\bigr).
\end{equation}
The empirical boundary loss uses $N_{b}$ random boundary points $\{x_{l}\}_{l=1}^{N_{b}}$ on $\partial\Omega$,
\begin{equation}
    \widetilde{\mathcal{L}}^{\partial\Omega}(\theta)
    =\frac{1}{N_{b}}\sum_{l=1}^{N_{b}}|u(x_{l};\theta)-g(x_{l})|^{2}.
    \label{eq:boundary_empirical_loss}
\end{equation}
The loss is optimized by a stochastic gradient descent method with a bootstrapping target: the inner expectation is pre-evaluated using the current network parameters, and the $n$-th update reads
\begin{equation}
    \theta_{n}=\theta_{n-1}-\alpha \nabla_{\theta}\widetilde{\mathcal{L}}_{n}(\theta_{n-1}),
    \quad \widetilde{\mathcal{L}}_{n}(\theta)=\widetilde{\mathcal{L}}^{\Omega}_{n}(\theta)+\widetilde{\mathcal{L}}^{\partial\Omega}(\theta).
    \label{eq:parameter_update}
\end{equation}

In the standard DFLM the interior collocation points are drawn from a fixed
distribution $\mu$ whose support covers $\Omega$; the canonical choice is the
uniform distribution, resampled independently at every iteration,
\begin{equation}
    X_{n}^{i}\sim \mathrm{Uniform}(\Omega),\qquad i=1,\ldots,N_{c},
    \label{eq:uniform_baseline}
\end{equation}
which we take as the baseline throughout this work.

\section{Screened Residual Diffusion} \label{sec:srdu}
We now introduce screened residual diffusion (SRD), an adaptive collocation strategy for DFLM.
Let $\mathcal{X}_n:=\{X_n^i\}_{i=1}^{N_c}\subset \Omega$ denote the set of interior collocation points used at iteration $n$. The initial collocation set is sampled independently from
$$X_1^i\sim \operatorname{Uniform}(\Omega), \quad i=1,\ldots,N_c.$$

Given $\mathcal{X}_n$ and the network parameters $\theta_{n-1}$, the standard DFLM training step is first performed. For each $X_n^i$, the empirical target $\hat y_i^{(n)}$ is constructed from stochastic walkers by~\eqref{eq:empirical_target}, and the network is updated from $\theta_{n-1}$ to $\theta_n$. We then define the empirical martingale residual at the current collocation point by
\begin{equation}
    \mathcal{R}(X_{n}^{i})
    :=
    \bigl|
        u(X_n^i;\theta_n)-\hat{y}^{(n)}_i
    \bigr|,
    \qquad i=1,\ldots,N_c.
    \label{eq:residual_def}
\end{equation}
Note that $\hat{y}_{i}^{(n)}$ is computed using the network parameters $\theta_{n-1}$ from the previous iteration.
This quantity is obtained directly from the pointwise discrepancy appearing in the DFLM training loss and therefore introduces no spatial differentiation of the network.
The magnitude of the empirical residual may vary substantially over the course of training. Since the purpose of the sampler is to distinguish the relative learning priorities of the current collocation points, we normalize the residuals by their empirical mean,
\begin{equation}
    M_n
    :=
    \frac{1}{N_c}
    \sum_{i=1}^{N_c} \mathcal{R}(X_{n}^{i}),
\end{equation}
and define
\begin{equation}
    \widetilde{\mathcal{R}}(X_{n}^{i})
    :=
    \frac{\mathcal{R}(X_{n}^{i})}{M_n},
    \qquad i=1,\ldots,N_c.
\end{equation}
This normalization removes the iteration-dependent overall scale while preserving the relative ordering of the residuals.
We use $\widetilde{\mathcal{R}}(X_{n}^{i})$ as the adaptive score for updating the collocation points.

\begin{figure}[htbp]
    \centering

    \begin{subfigure}[t]{0.24\textwidth}
        \centering
        \includegraphics[width=\linewidth]{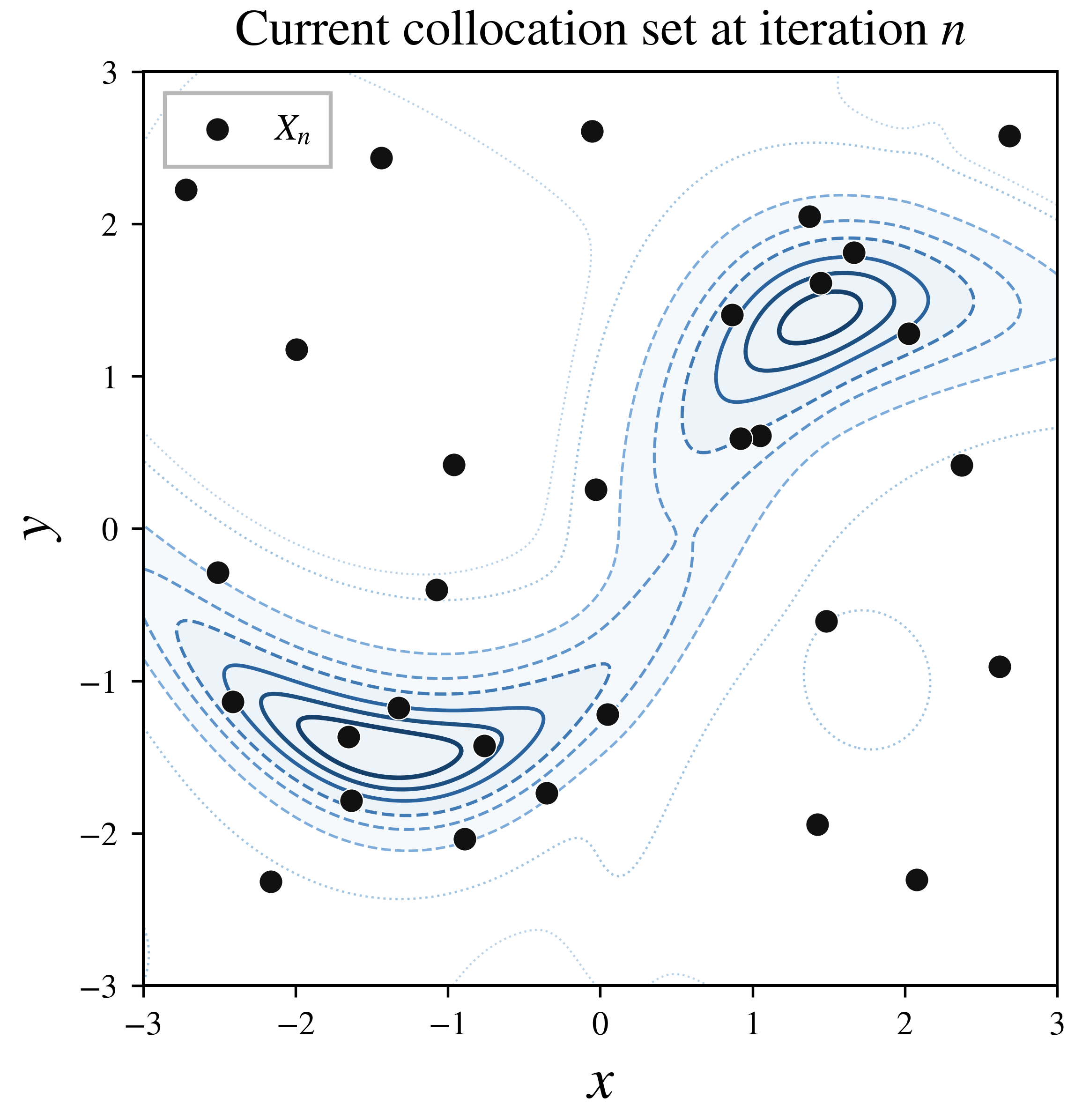}
    \end{subfigure}
    \hfill
    \begin{subfigure}[t]{0.24\textwidth}
        \centering
        \includegraphics[width=\linewidth]{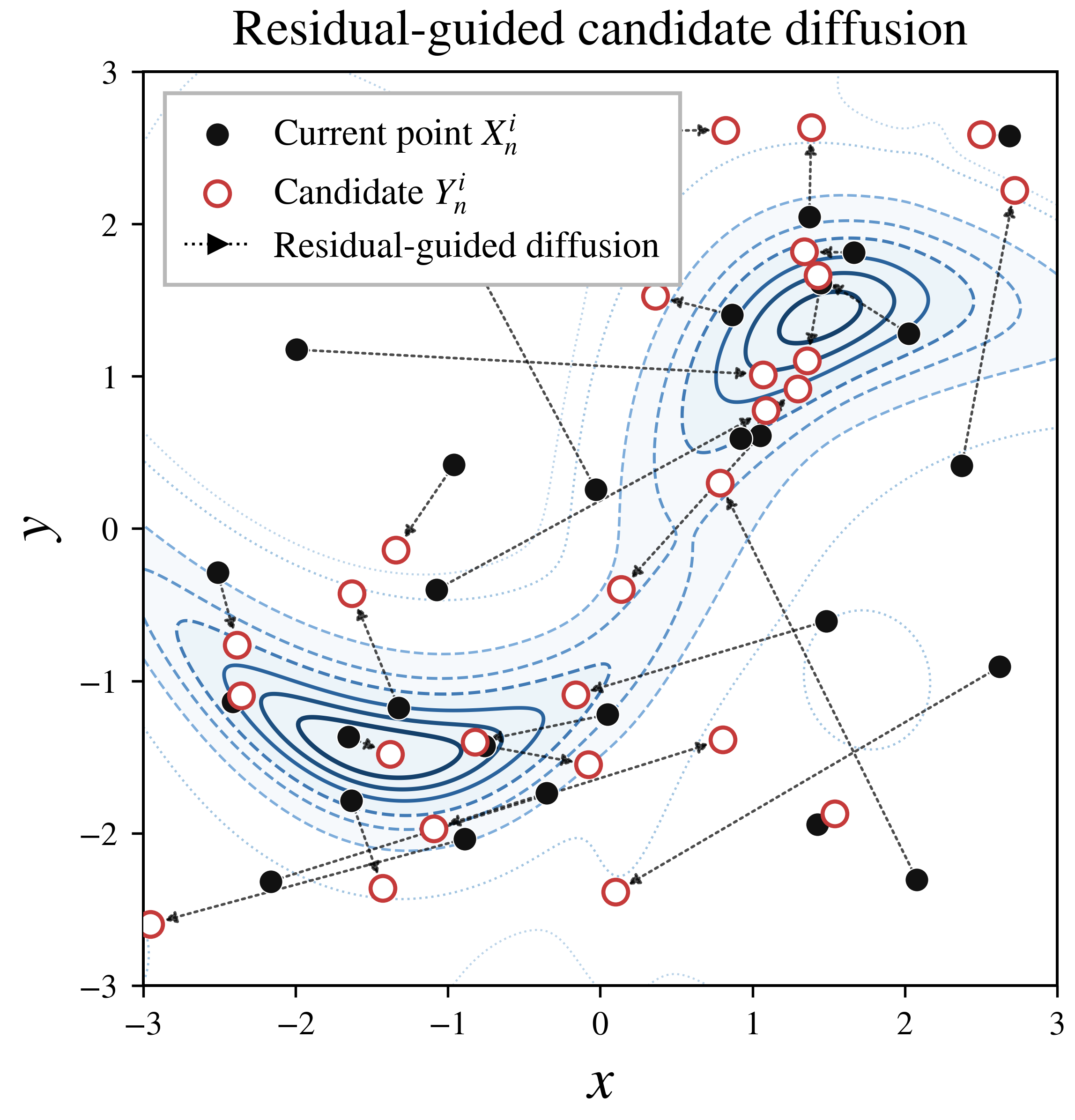}
    \end{subfigure}
    \hfill
    \begin{subfigure}[t]{0.24\textwidth}
        \centering
        \includegraphics[width=\linewidth]{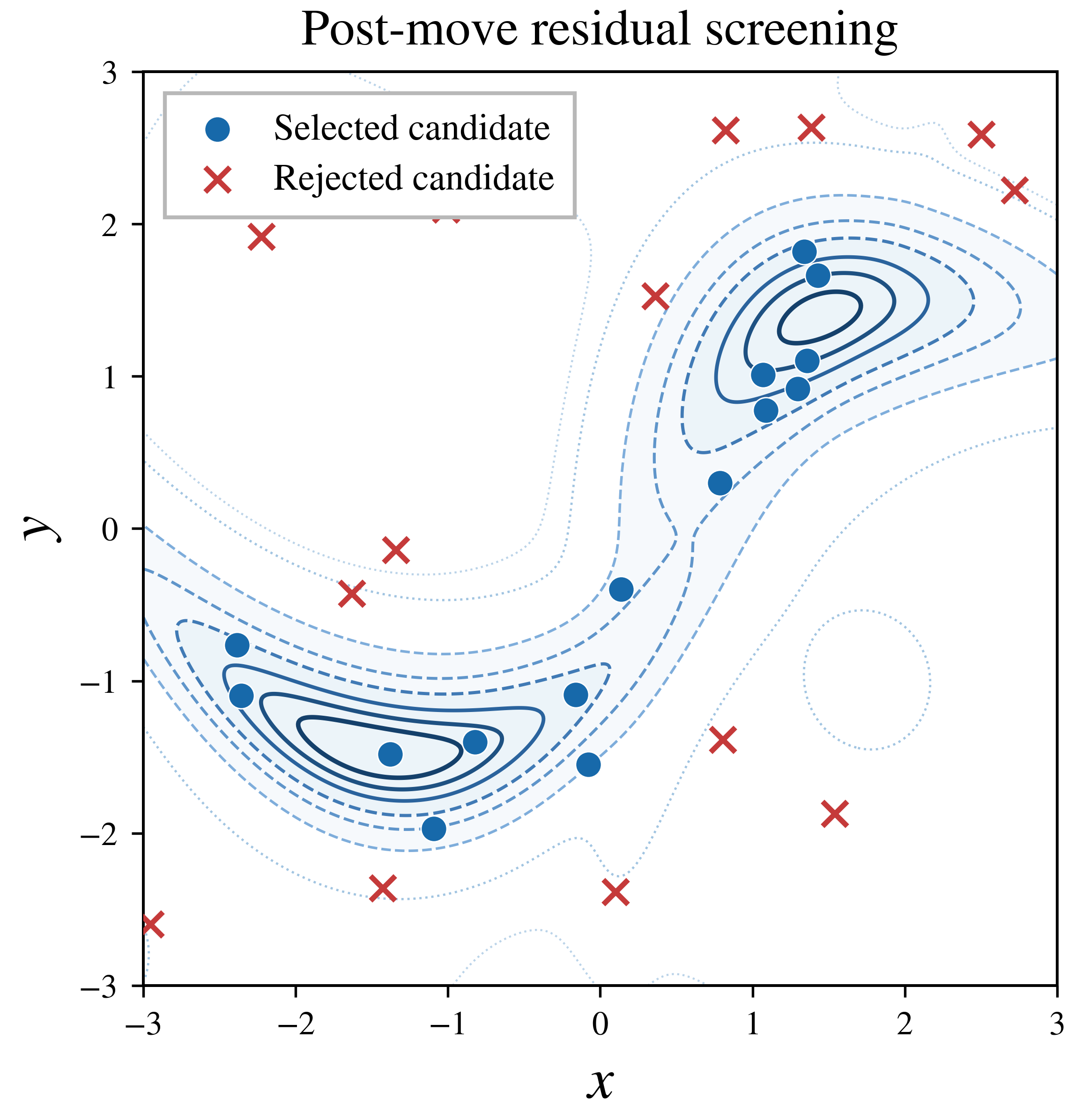}
    \end{subfigure}
    \hfill
    \begin{subfigure}[t]{0.24\textwidth}
        \centering
        \includegraphics[width=\linewidth]{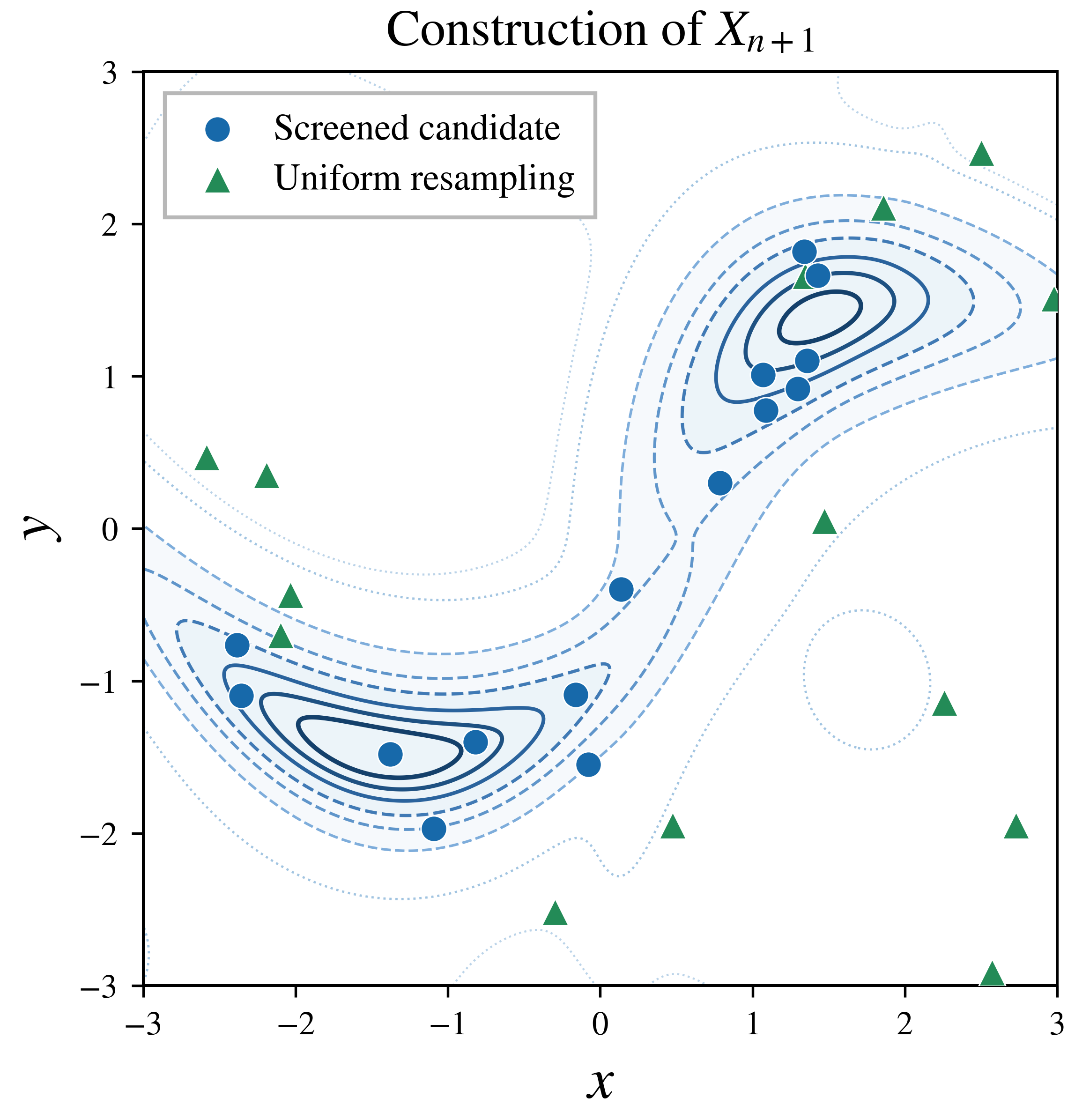}
    \end{subfigure}

    \caption{Schematic illustration of the SRD collocation update. From left to right: the current collocation set, residual-scaled candidate diffusion, post-move residual screening, and construction of the next collocation set by combining the selected candidates with uniformly resampled points.}
    \label{fig:collocation_update}
\end{figure}

At each iteration, after the DFLM training update, SRD constructs the next collocation set through three steps, as illustrated in Figure~\ref{fig:collocation_update}:
\begin{enumerate}[label=(\roman*)]
    \item \textbf{Propose:} For each current collocation point $X_n^i$, the residual $\widetilde{\mathcal{R}}(X_{n}^{i})$ determines the scale of a random move to generate a candidate location $Y_n^i$.
    Higher-residual points undergo more localizes diffusion, whereas lower-residual points undergo diffusion on larger spatial scales.

    \item \textbf{Screen:} The residual $\mathcal{R}(Y_n^i)$ is reevaluated at each candidate location, and the candidates are ranked according to their post-move residuals. A prescribed fraction $\gamma\in[0,1]$ of the candidates with the largest residuals is retained for the next collocation set.

    \item \textbf{Resampling:} The remaining collocation points are sampled independently from the uniform distribution over $\Omega$, maintaining domain-wide exploration.
\end{enumerate}

Overall, SRD exploits residual information through candidate diffusion and screening, while maintaining domain-wide exploration through uniform sampling.
The following subsections describe these three steps in detail.

\subsection{Propose: Residual-guided candidate diffusion} \label{subsec:Residual-Scaled Candidate Exploration}

The residual at a current collocation point provides an indication of where additional learning may be needed.
However, retaining only the current high-residual points limits spatial adaptation within their neighborhoods.
To address this, SRD generates new candidate locations through random moves whose scales are determined by the residuals at the current collocation points.

Using the scaled residual $\widetilde{\mathcal{R}}(X_{n}^{i})$, every current collocation point generates a candidate according to
\begin{equation}
    Y_n^i
    =
    X_n^i
    +
    \sqrt{
        \frac{2\Delta t_C}{\widetilde{\mathcal{R}}(X_{n}^{i})}
    }\,
    \xi_n^i,
    \qquad
    \xi_n^i\sim\mathcal{N}(0,I_k),
    \qquad
    i=1,\ldots,N_c,
\end{equation}
where $\Delta t_C>0$ is the collocation time-step controlling the reference scale of the spatial diffusion.

A point with a large residual therefore generates a relatively local proposal and continues to explore the neighborhood of a currently difficult location.
In contrast, a point with a small residual moves on a larger spatial scale. 
The update should not be interpreted as a directional drift toward a residual
maximum. 

This construction is particularly natural for DFLM because it uses only the scalar residual values already available from the training step.
No spatial derivative of the residual field is required. 
Thus, residual information modifies the diffusion scale while preserving the derivative-free character of the sampling procedure.

If a proposal $Y_n^i$ lies outside $\Omega$, we replace it by an independent draw from $\operatorname{Uniform}(\Omega)$ and reuse the notation $Y_n^i$ for the resulting admissible candidate.
At this stage, however, $Y_n^i$ is only a candidate: its generation does not imply that it will enter the next collocation set.

\subsection{Screen: Post-Move Screening and Candidate Selection}

The candidate moves in Section~\ref{subsec:Residual-Scaled Candidate Exploration} allow SRD to explore new locations, but the residuals at these locations are not necessarily determined by those at their departure points. 
In particular, controlling the move size using the pre-move residual $\widetilde{\mathcal{R}}(X_{n}^{i})$ does not guarantee that a candidate will have a high residual at its new location. 
SRD therefore reevaluates the residual at each proposed location and uses the post-move residuals to select candidates for the next collocation set.

For every candidate $Y_n^i$, we generate a new DFLM target using walkers initialized at $Y_n^i$ and the current network parameters
$\theta_n$. 

Denote this target by $\hat y_{i,\mathrm{cand}}^{(n)}$.
The corresponding post-move residual is
\begin{equation}
    \mathcal{R}(Y_{n}^{i})
    :=
    \left|
        u(Y_n^i;\theta_n)
        -
        \hat y_{i,\mathrm{cand}}^{(n)}
    \right|,
    \qquad
    i=1,\ldots,N_c.
\end{equation}

Let $\gamma\in[0,1]$ denote the adaptive fraction and define
\begin{equation}
    N_{\gamma}^{+}:=\left\lceil \gamma N_{c} \right\rceil.
\end{equation}
After evaluating all candidate residuals, let $\mathcal{I}_{n}^{+}$ denote the indices of the $N_\gamma^+$ candidates with the largest post-move residuals. Thus,
\begin{equation*}
    |\mathcal{I}_{n}^{+}|=N_{\gamma}^{+}
\end{equation*}
and
\begin{equation*}
    \mathcal{R}(Y_{n}^{i}) \geq \mathcal{R}(Y_{n}^{j}), \quad i\in \mathcal{I}_{n}^{+},\;j\notin \mathcal{I}_{n}^{+}, 
\end{equation*}
with ties resolved arbitrarily.

Thus, the adaptive portion of the next collocation set is determined by the residuals at the proposed locations rather than those at their departure points. 
This screening step ensures that candidate selection reflects the locations actually used in the next training iteration.

\subsection{Resampling: Uniform Resampling and Adaptive Fraction}
The screening step retains only candidates with relatively large post-move residuals. 
Using only these candidates, however, would make the next collocation set depend entirely on the residual information available at the current stage of training. 
Since the retained candidates concentrate in regions with large residual, the coverage of the domain by collocation points may deteriorate. 
SRD therefore combines the screened candidates with a residual-independent uniform-resampling component.

Let 
\begin{equation}
    N_\gamma^{-}=N_c-N_\gamma^{+}
\end{equation}
denoted the number of uniformly resampled points. 
The next collocation set is constructed by retaining the screened candidates indexed by $\mathcal I_n^{+}$ and replacing the remaining locations with independent uniform samples:
\begin{equation}
    X_{n+1}^i
    =
    \begin{cases}
        Y_n^i,
        & i\in \mathcal{I}_n^+,\\[2mm]
        Z_n^i,
        & i\notin \mathcal{I}_n^+,
    \end{cases}
    \qquad
    Z_n^i\sim\operatorname{Uniform}(\Omega).
\end{equation}

Hence, the next collocation set consists of $N_\gamma^{+}$ residual-guided candidates and $N_\gamma^{-}$ uniformly resampled points.
The former serves as the exploitation component, while the latter provides exploration independently of the current residual distribution.

The adaptive fraction $\gamma\in[0,1]$ controls the exploration-exploitation balance. 
When $\gamma=0$, all collocation points are uniformly resampled, recovering the standard uniform-resampling strategy used in DFLM. 
When $\gamma=1$, all candidates are retained and the explicit uniformly resampled component disappears.
For intermediate values $0<\gamma <1$, SRD combines residual-guided adaptation with continued domain-wide exploration. The effect of this balance is examined numerically in Section~\ref{sec:experiments}.
The complete procedure is summarized in Algorithm~\ref{alg:srdu}.

\begin{algorithm}
\caption{Screened Residual Diffusion (SRD)}
\label{alg:srdu}
\begin{algorithmic}[1]
\Require Domain $\Omega$; neural network $u(\cdot;\theta)$;
adaptive fraction $\gamma$;
$N_c,N_s,N_b$; walker time-step $\Delta t$;
collocation time step $\Delta t_C$;
stabilization parameter $\epsilon$;
learning rate $\alpha$;
number of iterations $N_{\mathrm{iter}}$
\Ensure Trained network parameters $\theta_{N_{\mathrm{iter}}}$

\State Initialize the network parameters $\theta_0$
\State Draw
$X_1^i\sim\operatorname{Uniform}(\Omega)$,
$i=1,\ldots,N_c$
\State Set
$N_{\gamma}^{+}\leftarrow\lceil\gamma N_c\rceil$

\For{$n=1,\ldots,N_{\mathrm{iter}}$}

    \State \textbf{Training-target computation:}
    For each $X_n^i$, simulate $N_s$ walkers using
    \eqref{eq:walker_sdes} with network parameters $\theta_{n-1}$,
    and compute $\hat y_i^{(n)}$ using
    \eqref{eq:empirical_target}

    \State \textbf{Network update:}
    Compute
    $\widetilde{\mathcal{L}}_n^\Omega
    +\widetilde{\mathcal{L}}^{\partial\Omega}$
    and update
    \[
        \theta_n
        \leftarrow
        \theta_{n-1}
        -
        \alpha
        \nabla_\theta
        \widetilde{\mathcal{L}}_n(\theta_{n-1})
    \]

    \State \textbf{Pre-diffusion residual evaluation:}
    Compute
    \[
        \mathcal{R}(X_{n}^{i})
        \leftarrow
        \left|
            u(X_n^i;\theta_n)-\hat y_i^{(n)}
        \right|,
        \qquad
        i=1,\ldots,N_c
    \]

    \State \textbf{Residual scaling:}
    Compute
    \[
        M_n
        \leftarrow
        \frac{1}{N_c}
        \sum_{i=1}^{N_c}\mathcal{R}(X_{n}^{i})
    \]

    \State Set
        $\widetilde{\mathcal{R}}(X_{n}^{i}) \leftarrow \mathcal{R}(X_{n}^{i})/M_n$
        for all $i$

    \State \textbf{Residual-based diffusion:}
    \For{$i=1,\ldots,N_c$}
        \State Draw
        $\xi_n^i\sim\mathcal{N}(0,I_k)$
        \State Set
        \[
            Y_n^i
            \leftarrow
            X_n^i
            +
            \sqrt{
                \frac{2\Delta t_C}
                     {\widetilde{\mathcal{R}}(X_{n}^{i})+\epsilon}
            }\,
            \xi_n^i
        \]
        \If{$Y_n^i\notin\Omega$}
            \State
            $Y_n^i
            \sim\operatorname{Uniform}(\Omega)$
        \EndIf
    \EndFor

    \State \textbf{Post-diffusion target and residual evaluation:}
    For each $Y_n^i$, simulate $N_s$ walkers using the current
    network parameters $\theta_n$, compute
    $\hat y_{i,\mathrm{cand}}^{(n)}$, and set
    \[
        \mathcal{R}(Y_{n}^{i})
        \leftarrow
        \left|
            u(Y_n^i;\theta_n)
            -
            \hat y_{i,\mathrm{cand}}^{(n)}
        \right|
    \]

    \State \textbf{Top-$\gamma$ selection:}
    Form ${\mathcal{I}}_n^{+}$ containing the indices
    of the $N_{\gamma}^{+}$ largest post-diffusion residuals

    \State \textbf{Retention and uniform resampling:}
    \For{$i=1,\ldots,N_c$}
        \If{$i\in{\mathcal{I}}_n^{+}$}
            \State
            $X_{n+1}^i\leftarrow Y_n^i$
        \Else
            \State
            $X_{n+1}^i
            \sim\operatorname{Uniform}(\Omega)$
        \EndIf
    \EndFor

\EndFor
\end{algorithmic}
\end{algorithm}

\section{Numerical Experiments} \label{sec:experiments}

We evaluate SRD on two benchmark problems with spatially localized solution structure: a Poisson problem with two sharp peaks and an elliptic interface problem. 
The two examples represent different localization geometries, with the former concentrating the main solution variation near isolated neighborhoods and the latter distributing it along an extended interface.

The experiments are designed to assess whether adaptive collocation placement improves the approximation accuracy of DFLM when the number of interior collocation points is fixed.
Throughout the main experiments, we use $N_c=500$ interior collocation points. 
Standard uniform resampling is used as the reference DFLM sampling strategy, while two ablation settings are included to examine the roles of candidate exploration and post-move screening in SRD.
All reported errors are averaged over five independent runs with different random seeds.

\subsection{Experimental Setup}
\label{subsec:experimental_setup}

\subsubsection{Common Training Configuration}
\label{subsubsec:common_training}

For each benchmark, all sampling strategies use the same neural network architecture, optimizer, learning-rate schedule, DFLM walker parameters, number of interior collocation points, and total number of training iterations. 
Thus, within a given problem, the sampling strategy changes only how the interior collocation set is updated during training.

The walker time interval $\Delta t$ defined in Section~2.2 determines the stochastic time horizon used to construct the DFLM target, whereas the collocation time step $\Delta t_C$, introduced in Section~\ref{subsec:Residual-Scaled Candidate Exploration}, controls the spatial scale of residual-guided candidate moves.

Both benchmark problems use $N_c=500$ interior collocation points and $N_s=500$ stochastic walkers per collocation point. 
In each case, the network is trained for $100,000$ iterations using the Adam optimizer with ReLU activation and an initial learning rate of $10^{-4}$.

The network architectures and learning-rate schedules differ between the two problems. 
For the sharp-peak problem, the network consists of four hidden layers with 200 neurons each, and the learning rate is multiplied by $0.99$ every $5000$ iterations. 
In contrast, the interface problem employs four hidden layers with 128 neurons each, with the learning rate multiplied by $0.90$ at the same interval. 
The walker discretization parameters are also problem-dependent: $\delta t=10^{-5}$ and $m=40$ (corresponding to $\Delta t=4\times10^{-4}$) for the sharp-peak problem, and $\delta t=10^{-3}$ and $m=10$ (corresponding to $\Delta t=10^{-2}$) for the interface problem.

\subsubsection{Ablation Settings}

The proposed SRD method combines three sampling mechanisms: residual-scaled candidate diffusion, post-move residual screening, and uniform resampling.
The first uses the residual at the current collocation point to control the spatial scale of the candidate move.
The second reevaluates the residual at the proposed location before deciding whether the candidate is retained.
The third reserves part of the collocation set for residual-independent uniform sampling.
To help interpret the contribution of these components, we consider two ablation settings obtained by removing selected components of the full SRD design.

In the first ablation, we retain the residual-guided allocation and uniformly resampled components of SRD while removing candidate diffusion.
At each iteration, the current collocation points are ranked according to their empirical martingale residuals, a fraction $\gamma$ of the highest-residual points is retained, and the remaining points are resampled uniformly over $\Omega$.
Thus, adaptation acts directly on the current collocation set without exploring new nearby candidate locations.

In the second ablation, we retain the residual-scaled diffusion and uniform component of SRD while removing post-move screening.
A fraction of the collocation set is assigned to residual-scaled diffusion according to the pre-move residuals, while the remaining points are sampled uniformly.
The moved points are accepted directly without reevaluating their residuals at the proposed locations.
This construction isolates the effect of residual-guided spatial motion without candidate verification.

These ablations are included to examine how the full SRD design differs from variants that omit either candidate diffusion or post-move screening.
We also examine the limiting values of the adaptive fraction $\gamma$. 
When $\gamma=0$, no residual-guided candidate is retained and the procedure reduces to standard uniform resampling. 
When $\gamma=1$, all generated candidates are retained, so the explicit uniform-resampled component disappears and post-move screening no longer affects the allocation.
We therefore treat $\gamma=0,1$ as an endpoint settings of the SRD framework.

\subsubsection{Hyperparameter Selection}

The sampling hyperparameters are selected from prescribed grids. 
For the adaptive fraction, we use

$$
\gamma \in \{0.1,0.3,0.5\}
$$

for the two ablation settings and SRD. 
For SRD, we additionally evaluate the limiting case $\gamma=1$, in which the explicit uniformly resampled component disappears..
The other endpoint, $\gamma=0$, coincides with standard uniform resampling and is therefore represented directly by the uniform baseline.

For the no-screening ablation and SRD, the collocation time step is tested over

$$
\Delta t_C
\in
\{10^{-4},10^{-3},10^{-2},10^{-1}\}.
$$

The no-candidate-exploration ablation does not involve candidate diffusion and therefore has no associated $\Delta t_C$.

For each sampling strategy, the main comparison reports the hyperparameter configuration that attains the smallest mean relative $L^2$ error among the tested settings. The complete hyperparameter sweeps with $N_c=500$ are reported in the Appendix~\ref{Appendix: More Experiment Results}.

The approximation accuracy is measured at the final training iteration by the relative $L^2$ error
$$
\frac{
\left|
u(\cdot;\theta_{N_{\mathrm{iter}}})-u^*
\right|_{L^2(\Omega)}
}{
\left|
u^*
\right|_{L^2(\Omega)}
},
$$

where $u^*$ denotes the exact solution. Each configuration is repeated over five independent runs with different random seeds, and we report the mean relative $L^2$ error together with its standard deviation.
All sampling strategies are compared using $N_c=500$ interior collocation points and the same number of training iterations for each benchmark.

\subsection{Peak Problem}
\label{subsec:peak_problem}

\subsubsection{Problem Setting}
\label{subsubsec:peak_setting}

We first consider a Poisson problem whose solution contains strongly
localized spatial features. 
Let
$\Omega=[-0.5,0.5]^2$,
and consider
\begin{equation}
\begin{cases}
    -\Delta u=f,
    & \text{in }\Omega,\\
    u=g,
    & \text{on }\partial\Omega.
\end{cases}
\end{equation}
The source term $f$ and boundary data $g$ are chosen so that the exact solution is
\begin{equation}
\begin{aligned}
u(x,y)
={}&
\exp\left(
    -1000\left\|(x,y)-(0.25,0.25)\right\|^2
\right)
\\
&+
\exp\left(
    -1000\left\|(x,y)+(0.25,0.25)\right\|^2
\right).
\end{aligned}
\end{equation}

The solution consists of two narrow Gaussian peaks centered at $(0.25,0.25)$ and $(-0.25,-0.25)$. Since the regions of rapid spatial variation occupy only small neighborhoods of the domain, uniform sampling places only a correspondingly small fraction of the collocation points near these features. This problem therefore provides a simple test of whether residual-guided collocation updates can improve the resolution of sharply localized solution structure.

\subsubsection{Numerical Results}
\label{subsubsec:peak_results}

Table~\ref{table:main_results} summarizes the mean relative $L^2$ errors for the peak problem with $N_c=500$. 
Standard uniform resampling yields a mean error of $4.7758\%$, whereas SRD achieves the lowest mean error of $2.2288\%$. 
This corresponds to an approximately $53\%$ reduction relative to uniform resampling under the same collocation size and number of training iterations.

The ablation results help interpret the roles of the components used in SRD.
Removing candidate exploration gives a mean error of $2.4749\%$, indicating that retaining high-residual current locations can be effective for this strongly localized problem even without spatial candidate exploration.
Removing post-move screening yields a larger error of $4.3547\%$.
Since this setting uses residual-scaled candidate motion but accepts the moved points without reevaluating their residuals, the lower error obtained by the full SRD method is consistent with the benefit of reevaluating candidate locations before they are admitted to the adaptive portion of the next collocation set.

The role of uniform resampling can be further examined through the $\gamma=1$ endpoint.
This setting gives a mean error of $2.5063\%$, while the best SRD result is obtained at $\gamma=0.5$ and $\Delta t_C=10^{-4}$. 
Thus, within the tested parameter grid, the best performance is achieved with a nonzero uniformly resampled component rather than with fully residual-guided diffusion.
Overall, the peak results are consistent with the SRD design that balances residual-guided exploitation with uniform exploration.

\begin{figure}[t]
    \centering
    \includegraphics[width=\textwidth]{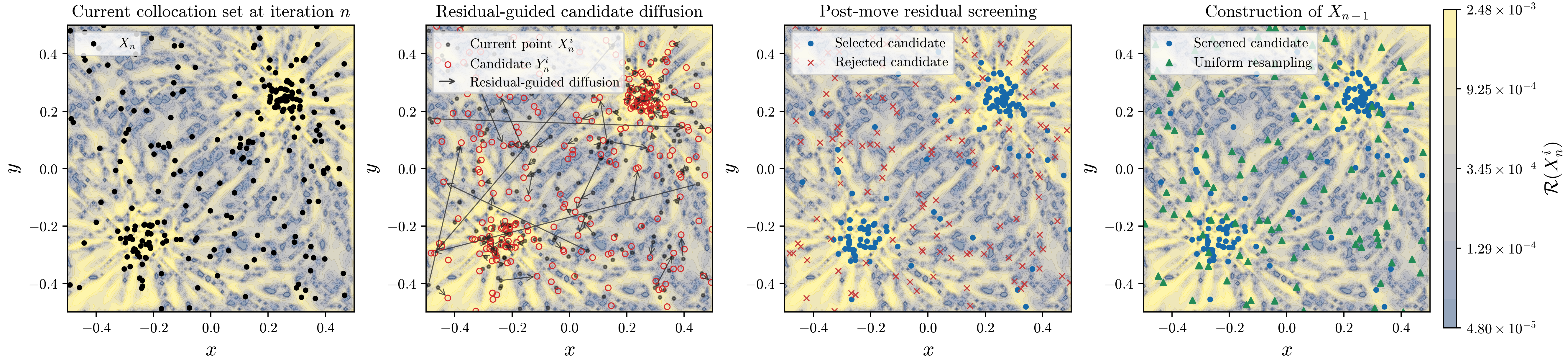}
    \caption{
    Illustration of the SRD collocation update for the peak problem.
    From left to right: the current collocation set $X_n$,
    residual-guided candidate diffusion,
    post-move residual screening,
    and construction of the next collocation set $X_{n+1}$.
    Blue dots indicate selected candidates, red crosses indicate
    rejected candidates, and green triangles indicate uniformly
    resampled points.
    The selected candidates concentrate near the two localized
    peak regions, while uniform resampling maintains domain-wide coverage.
    }
    \label{fig:srd_peak_sampling}
\end{figure}

To illustrate how SRD redistributes collocation points, Figure~\ref{fig:srd_peak_sampling} shows the construction of the next collocation set for the peak problem.
Residual-guided exploration generates candidate locations with step sizes determined by the residuals at the current collocation points.
Subsequent post-move screening preferentially retains candidates near the two localized peak regions, while uniform resampling distributes the remaining points throughout the domain.
This illustrates how SRD combines local refinement around sharp solution features with continued domain-wide exploration.

\begin{figure}
    \centering
    \includegraphics[width=1.0\linewidth]{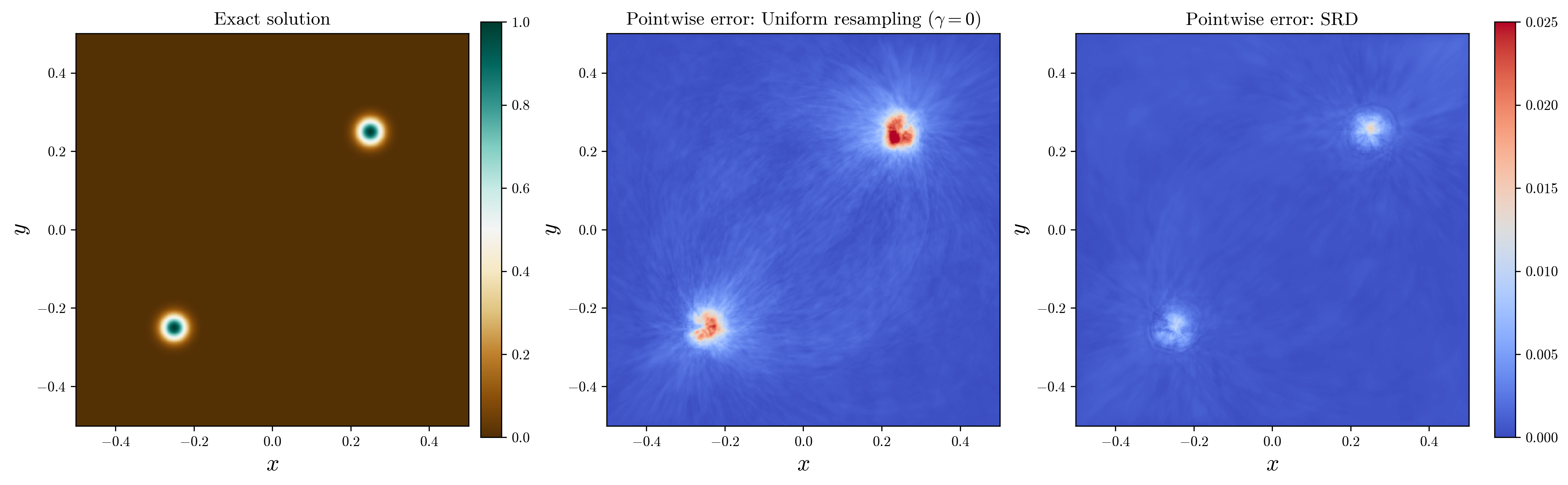}
    \caption{Exact solution and pointwise absolute errors for the peak problem. Left: exact solution. Middle: uniform resampling ($\gamma=0$). Right: SRD ($\gamma=0.5$, $\Delta t_{C}=10^{-4}$).}
    \label{fig:approx_peak}
\end{figure}

Figure~\ref{fig:approx_peak} provides a spatial view of the approximation errors for the peak problem. 
Under uniform resampling, the largest pointwise errors are concentrated near the two narrow peaks, where the solution varies most rapidly. 
SRD substantially reduces the magnitude and spatial extent of these localized errors. 
This qualitative comparison is consistent with the lower relative $L^{2}$ error reported in Table~\ref{table:main_results} and illustrates how residual-guided collocation placement improves resolution in the difficult local regions.

Figure~\ref{fig:gamma_sweep} further illustrates the sensitivity of SRD to the adaptive fraction $\gamma$ and the collocation time step $\Delta t_C$.
For the peak problem, intermediate adaptive fractions substantially reduce the mean error relative to uniform resampling for the smaller tested values of $\Delta t_C$.
The lowest mean error is obtained at $\gamma=0.5$ and $\Delta t_C=10^{-4}$.
The error does not decrease monotonically as $\gamma$ approaches one; instead, the purely residual-scaled diffusion endpoint gives a larger error than the best interior setting.
The dependence on $\Delta t_C$ is also visible, with the largest tested collocation time step becoming unfavorable as the adaptive fraction increases.
These results indicate that, for the sharply localized peak structure, the residual-guided component is most effective when combined with a nonzero uniformly resampled component and a moderate spatial exploration scale.

\subsection{Interface Problem}
\label{subsec:interface_problem}

\subsubsection{Problem Setting}
\label{subsubsec:interface_setting}

We next consider an elliptic interface problem in which the region requiring additional resolution is distributed along a closed interface rather than concentrated near isolated points.

Let
\begin{equation}
    \Omega_0
    =
    \{(\rho,\vartheta):0\leq\rho<1\},
    \qquad
    \Omega_1
    =
    \{(\rho,\vartheta):1<\rho<2\},
\end{equation}
and let
\begin{equation}
    \Gamma
    =
    \{(\rho,\vartheta):\rho=1\}
\end{equation}
denote the interface. We consider
\begin{equation}
\begin{cases}
    \nabla\cdot(\sigma_0\nabla u)=g,
    & \text{in }\Omega_0,\\
    \nabla\cdot(\sigma_1\nabla u)=g,
    & \text{in }\Omega_1,\\
    u=h,
    & \text{on }\partial\Omega,\\
    [u]=\Delta V,
    & \text{on }\Gamma,\\
    \left[\sigma\frac{\partial u}{\partial n}\right]=0,
    & \text{on }\Gamma.
\end{cases}
\end{equation}

Following the DFLM treatment of discontinuous diffusion coefficients, we introduce the smoothed coefficient
\begin{equation}
    \sigma^\epsilon(x,y)
    =
    \frac{\sigma_1-\sigma_0}
    {1+\exp\left(-(\|(x,y)\|-1)/\epsilon\right)}
    +\sigma_0,
    \qquad
    \epsilon>0.
\end{equation}
The stochastic target and walker dynamics are modified accordingly as
\begin{equation}
    q(\Delta t;u,x,\{X_s\})
    =
    \left\{
        u(X_{\Delta t};\theta)
        -
        \left(
        \mathbf{1}_{\Omega_0}(X_0)
        -
        \mathbf{1}_{\Omega_1}(X_{\Delta t})
        \right)
    \right\}
    -
    \int_0^{\Delta t} g\,ds,
\end{equation}
with
\begin{equation}
    X_{\Delta t}
    =
    X_0
    +
    \nabla\sigma^\epsilon(X_0)\Delta t
    +
    \sqrt{
        2\sigma^\epsilon(X_0)\Delta t
    }\,
    \mathcal{N}(0,I_2).
\end{equation}

We set
\begin{equation}
    g=1,
    \qquad
    \Delta V=1,
    \qquad
    \sigma_0=0.2,
    \qquad
    \sigma_1=0.7,
    \qquad
    \epsilon=0.01,
\end{equation}
with
\begin{equation}
    h
    =
    1+\frac{4}{\sigma_0}
    +\frac{3}{4\sigma_1}.
\end{equation}
The exact solution is
\begin{equation}
u(x,y)
=
\begin{cases}
    \displaystyle
    \frac{1}{4\sigma_0}\rho^2,
    & \rho<1,\\[3mm]
    \displaystyle
    \frac{1}{4\sigma_1}\rho^2
    +
    \left(
        1-\frac{1}{4\sigma_1}
        +\frac{1}{4\sigma_0}
    \right),
    & 1<\rho<2.
\end{cases}
\end{equation}

Unlike the peak problem, the difficult region in this example is distributed along the entire interface $\Gamma$. 
The benchmark therefore tests the sampling strategies in a qualitatively different localized geometry: additional resolution is required near an extended codimension one structure rather than near a small number of isolated neighborhoods.

\subsubsection{Numerical Results}
\label{subsubsec:interface_results}

Table~\ref{table:main_results} summarizes the mean relative $L^2$ errors for the interface problem with $N_c=500$. 
Uniform resampling yields a mean error of $2.1804\%$, whereas SRD achieves the lowest mean error of $1.7541\%$, corresponding to an approximately $20\%$ reduction. 
Although the improvement is more moderate than in the peak problem, SRD again provides the lowest mean error among the compared sampling strategies.

\begin{figure}[t]
    \centering
    \includegraphics[width=\textwidth]{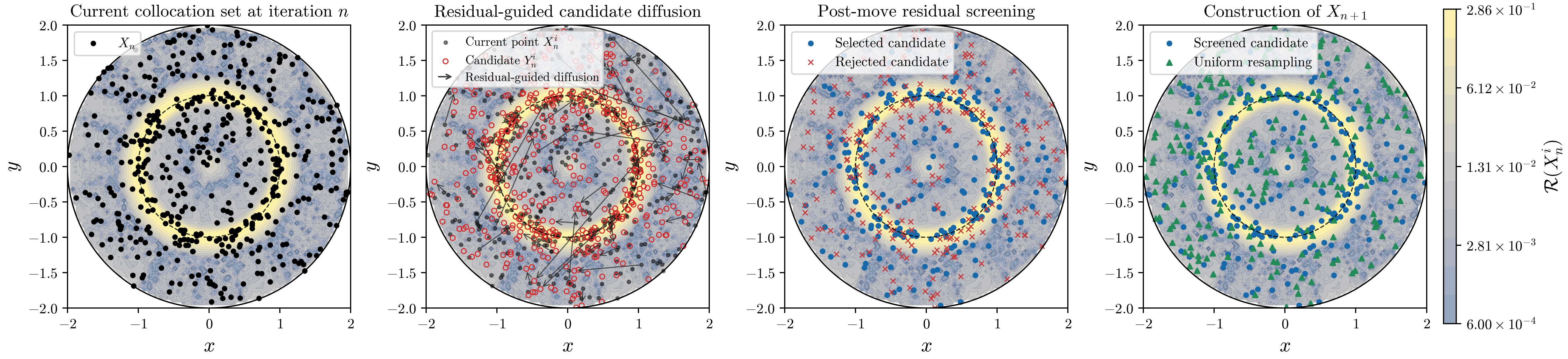}
    \caption{
    Illustration of the SRD collocation update for the interface problem.
    From left to right: the current collocation set $X_n$,
    residual-guided candidate diffusion,
    post-move residual screening,
    and construction of the next collocation set $X_{n+1}$.
    Blue dots indicate selected candidates, red crosses indicate
    rejected candidates, and green triangles indicate uniformly
    resampled points.
    The selected candidates concentrate along the circular
    interface, while uniform resampling maintains coverage
    of the surrounding domain.
    }
    \label{fig:srd_interface_sampling}
\end{figure}

Figure~\ref{fig:srd_interface_sampling} illustrates the collocation update for the interface problem.
Unlike the peak problem, where the selected candidates concentrate near two isolated locations, the retained candidates are distributed along the circular interface $\Gamma$.
Post-move screening preferentially selects candidates in this extended region, while uniform resampling maintains coverage of both the interior and exterior regions.
Thus, the same SRD procedure adapts the collocation distribution to a different geometry of localized solution features.

\begin{figure}
    \centering
    \includegraphics[width=1.0\linewidth]{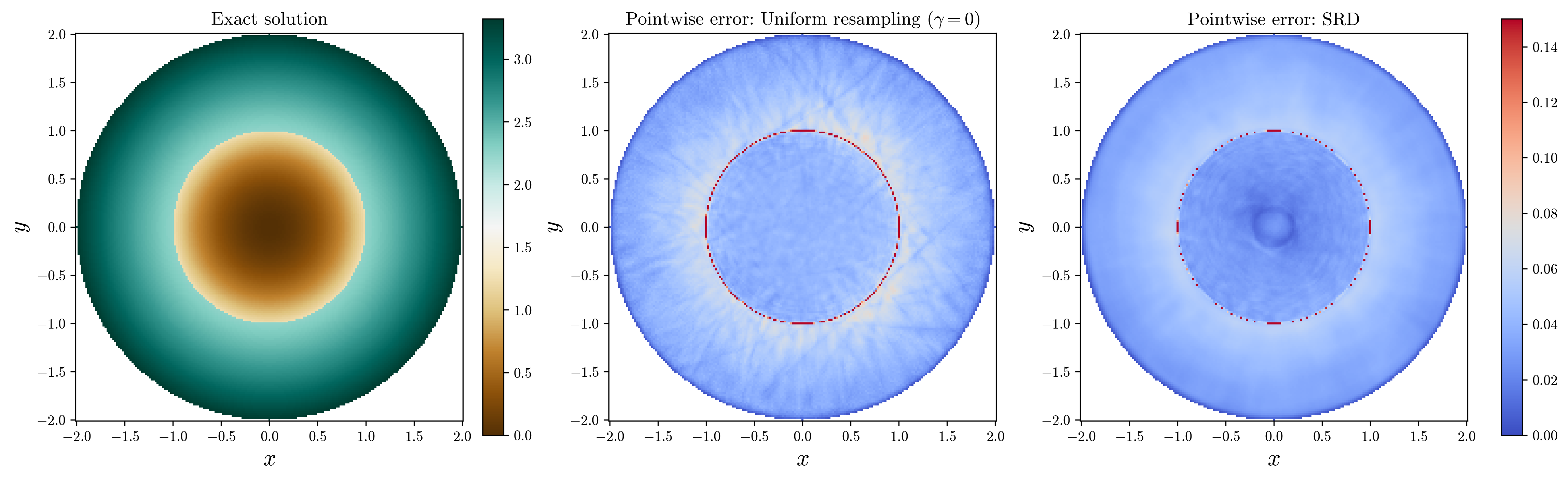}
    \caption{Exact solution and pointwise absolute errors for the interface problem. Left: exact solution. Middle: uniform resampling ($\gamma=0$). Right: SRD ($\gamma=0.5$, $\Delta t_{C}=10^{-4}$).}
    \label{fig:approx_interface}
\end{figure}

Figure~\ref{fig:approx_interface} shows the corresponding spatial distribution of the approximation error. 
With uniform resampling, elevated errors are concentrated along the circular interface, reflecting the extended region of localized difficulty in this problem. 
SRD reduces these interface-localized errors over much of the domain. 
The improvement is less pronounced than in the peak problem, but the spatial comparison is consistent with the reduction in mean relative $L^{2}$ error reported in Table~\ref{table:main_results}.

The ablation settings exhibit a different behavior from those in the peak problem.
Removing candidate exploration gives a mean error of $6.2639\%$ with a relatively large standard deviation, indicating that repeatedly retaining high-residual current locations performs poorly and with high variability in this interface setting.
Removing post-move screening gives a substantially smaller error of $1.9661\%$, but remains less accurate than the full SRD method.
Since this setting retains residual-scaled candidate exploration while omitting post-move screening, the lower error obtained by SRD is again consistent with the benefit of evaluating proposed locations before they are admitted to the adaptive portion of the next collocation set.

The $\gamma=1$ endpoint, in which the explicit uniformly resampled component is absent, gives a mean error of $1.9488\%$. 
The best SRD result is instead obtained at the interior setting $\gamma=0.5$ with $\Delta t_C=10^{-4}$. 
Thus, within the tested parameter grid, the best-performing configuration again combines residual-guided candidate diffusion with a nonzero uniformly resampled component.
Compared with the sharp-peak problem, the gain from adaptive sampling is smaller, which is consistent with the different geometry of the localized structure: the peak problem contains two isolated narrow features, whereas the present difficulty is distributed along an extended interface. 
Nevertheless, SRD attains the lowest mean error in both benchmarks, showing consistent improvement across two qualitatively different localized solution structures.

\begin{figure}[htbp]
    \centering

    \begin{subfigure}[t]{0.49\textwidth}
        \centering
        \includegraphics[width=\linewidth]{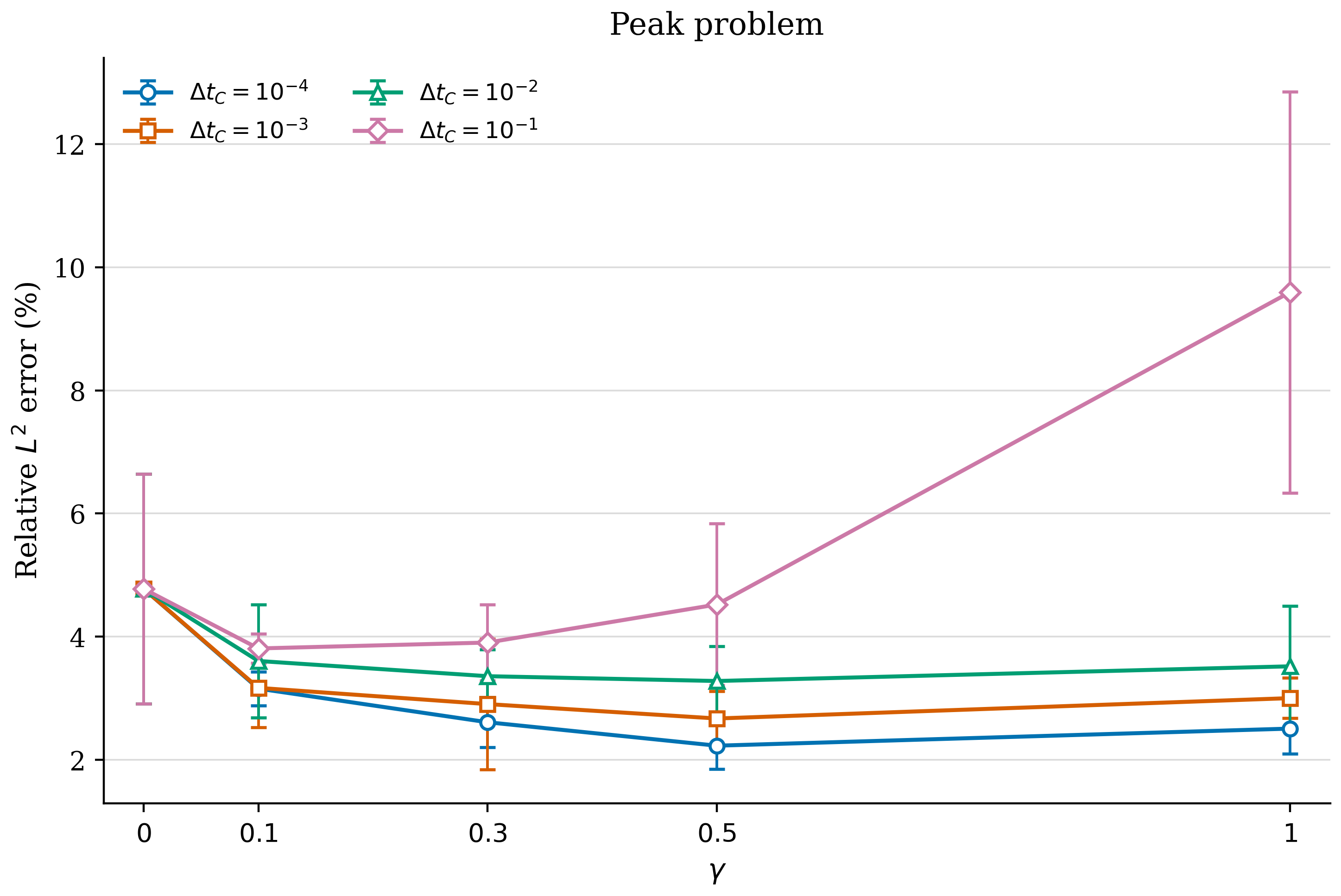}
    \end{subfigure}
    \hfill
    \begin{subfigure}[t]{0.49\textwidth}
        \centering
        \includegraphics[width=\linewidth]{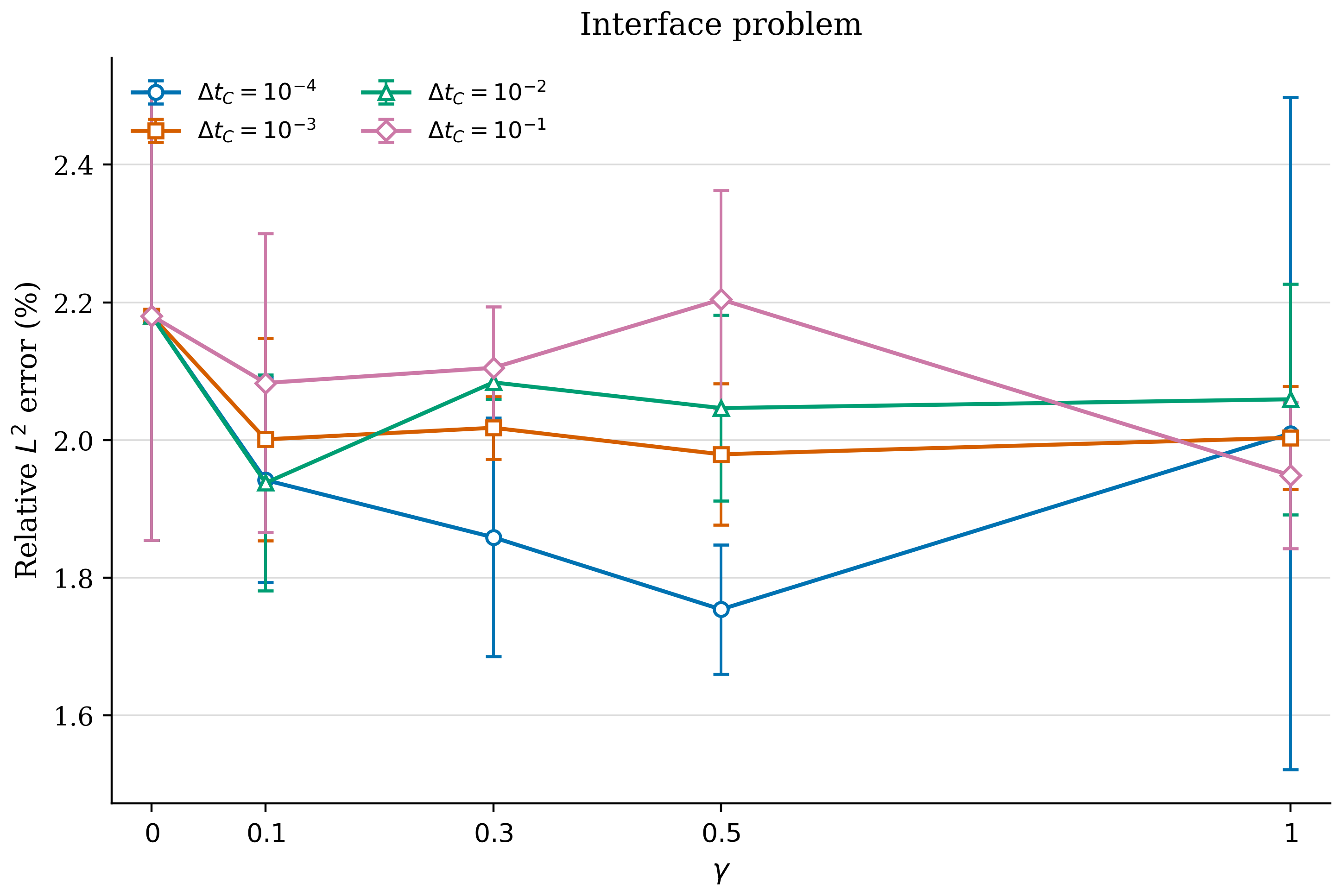}
    \end{subfigure}

    \caption{Sensitivity of SRD to the adaptive fraction $\gamma$ and collocation time step $\Delta t_C$ with $N_{c}=500$. Markers denote the mean relative $L^2$ error over five independent runs, and error bars indicate one standard deviation. The case $\gamma=0$ corresponds to uniform resampling, whereas $\gamma=1$ corresponds to the endpoint without explicit uniform resampling. Left: peak problem. Right: interface problem.}
    \label{fig:gamma_sweep}
\end{figure}

The right panel of Figure~\ref{fig:gamma_sweep} shows a different parameter dependence for the interface problem.
Compared with the peak problem, the variation across the tested values of $\gamma$ and $\Delta t_C$ is smaller and less monotone.
Nevertheless, the lowest mean error is again obtained at the interior setting $\gamma=0.5$ with $\Delta t_C=10^{-4}$.
The purely residual-scaled diffusion endpoint $\gamma=1$ remains competitive, but does not improve upon this interior configuration.
Thus, although the interface problem is less sensitive to the precise choice of the sampling parameters, the best tested configuration still retains a nonzero uniformly resampled component.

\begin{table}[t]
\centering
\small
\setlength{\tabcolsep}{6pt}

\renewcommand{\arraystretch}{1.15}
\begin{tabularx}{\textwidth}{
    >{\raggedright\arraybackslash}X
    >{\centering\arraybackslash}p{0.25\textwidth}
    >{\centering\arraybackslash}p{0.25\textwidth}
}
\toprule
\textbf{Setting}
& \textbf{Peak problem}
& \textbf{Interface problem} \\
\midrule

Endpoint: $\gamma=0$ (uniform resampling)
& $4.7758 \pm 1.8692$
& $2.1804 \pm 0.3255$ \\

\addlinespace[2pt]
SRD w/o candidate diffusion
& $2.4749 \pm 0.4051$
& $6.2639 \pm 3.9758$ \\

SRD w/o post-move screening
& $4.3547 \pm 1.2158$
& $1.9661 \pm 0.0720$ \\

\addlinespace[2pt]
Endpoint: $\gamma=1$ (no uniform resampling)
& $2.5063 \pm 0.4114$
& $1.9488 \pm 0.1062$ \\

\midrule
\textbf{SRD (full)}
& $\bm{2.2288 \pm 0.3805}$
& $\bm{1.7541 \pm 0.0937}$ \\

\bottomrule
\end{tabularx}
\caption{
Mean relative $L^2$ error in percent ($\pm$ standard deviation) over
$5$ independent runs with $N_c=500$.
Uniform resampling is the standard DFLM reference.
The two ablation settings remove candidate diffusion and post-move screening, respectively, from the full SRD procedure.
The cases $\gamma=0$ and $\gamma=1$ correspond to uniform resampling and the no-uniform-resampling endpoint, respectively.
For the two ablation settings and SRD, the best-performing hyperparameter configuration among the tested settings is reported.
Boldface indicates the lowest mean error for each benchmark.
}
\label{table:main_results}

\end{table}

\section{Conclusion}\label{sec:conclusion}

We proposed screened residual diffusion (SRD), an adaptive collocation strategy for the derivative-free loss method (DFLM) in problems with spatially localized solution structure.
SRD uses the empirical martingale residual available from the DFLM training procedure to control residual-scaled candidate exploration, reevaluates the residual at the proposed locations before candidate selection, and retains a uniformly resampled component for continued domain exploration. 
In this way, the method adapts the spatial distribution of collocation points while preserving the derivative-free character of DFLM.

Numerical experiments on a sharp-peak Poisson problem and an elliptic interface problem showed that SRD achieved the lowest mean relative $L^2$ error among the tested sampling settings with $N_c=500$. 
Relative to standard uniform resampling, the mean error was reduced by approximately $53\%$ for the peak problem and $20\%$ for the interface problem. 
The ablation comparisons were consistent with the roles of spatial candidate exploration and post-move screening in the SRD design. 
In both benchmarks, the best tested SRD configuration also used an interior adaptive fraction, indicating that a combination of residual-guided adaptation and uniform resampling was preferable to either limiting regime within the tested parameter range.

The present study is limited to two-dimensional benchmark problems with relatively simple domain geometries, and the numerical comparisons are performed at fixed collocation size and fixed training iterations rather than at matched computational cost.
In particular, the post-move screening step of SRD requires an additional stochastic target evaluation at the candidate locations.
Future work will investigate whether the proposed sampling strategy continues to improve upon uniform resampling in more challenging settings, including high-dimensional or geometrically complex domains and problems with thin localized structures such as boundary layers.
It will also be important to study the accuracy--cost trade-off introduced by candidate screening and to develop adaptive choices of the sampling parameters $\gamma$ and $\Delta t_C$ for different solution geometries.

\section*{Declaration of generative AI and AI-assisted technologies in the manuscript preparation process}

During the preparation of this work, the authors used two large language models (LLMs), ChatGPT (OpenAI) and Claude (Anthropic), to improve the clarity and readability of the manuscript. 
These tools were also used to assist in code development and debugging for numerical experiments and to develop visualization scripts based on the numerical results. 
After using these tools, the authors reviewed, edited, and verified the content and code as needed. 
The authors take full responsibility for the content of the published article.

\section*{Declaration of competing interest}
The authors declare that they have no known competing financial interests or personal relationships that could have appeared to influence the work reported in this paper.

\section*{Acknowledgements.}
JH is supported by NSF DMS-2607647. YL is supported by NSF DMS-2607646 and
ONR MURI N00014-20-1-2595. JY and YH are supported by the Institute of Information \& Communications Technology Planning \& Evaluation (IITP) grants funded by the Korea government (MSIT) (No. RS-2020-II201336, Artificial Intelligence Graduate School Program (UNIST); No. RS-2025-25442824, AI Star Fellowship Program (Ulsan National Institute of Science and Technology)). DL is supported by the National Research Foundation of Korea (NRF) grant funded by the Korea government (MSIT) (No. RS-2026-25493701) and the 2025 Research Fund (1.250006.01) of UNIST (Ulsan National Institute of Science and Technology).

{\small
\bibliographystyle{siam}
\bibliography{main_dflm_arxiv}

@article{raissi2019physics,
  title={Physics-informed neural networks: A deep learning framework for solving forward and inverse problems involving nonlinear partial differential equations},
  author={Raissi, Maziar and Perdikaris, Paris and Karniadakis, George E},
  journal={Journal of Computational physics},
  volume={378},
  pages={686--707},
  year={2019},
  publisher={Academic Press}
}

@article{yu2018deep,
  title={The deep Ritz method: a deep learning-based numerical algorithm for solving variational problems},
  author={Yu, Bing and others},
  journal={Communications in Mathematics and Statistics},
  volume={6},
  number={1},
  pages={1--12},
  year={2018},
  publisher={Springer}
}

@article{han2017deep,
  title={Deep learning-based numerical methods for high-dimensional parabolic partial differential equations and backward stochastic differential equations},
  author={Han, Jiequn and Jentzen, Arnulf and others},
  journal={Communications in mathematics and statistics},
  volume={5},
  number={4},
  pages={349--380},
  year={2017},
  publisher={Springer}
}

@article{han2020derivative,
  title={A derivative-free method for solving elliptic partial differential equations with deep neural networks},
  author={Han, Jihun and Nica, Mihai and Stinchcombe, Adam R},
  journal={Journal of Computational Physics},
  volume={419},
  pages={109672},
  year={2020},
  publisher={Elsevier}
}

@article{han2023neural,
  title={A neural network approach for homogenization of multiscale problems},
  author={Han, Jihun and Lee, Yoonsang},
  journal={Multiscale Modeling \& Simulation},
  volume={21},
  number={2},
  pages={716--734},
  year={2023},
  publisher={SIAM}
}

@article{han2026analysis,
  title={An analysis of the derivative-free loss method for solving PDEs},
  author={Han, Jihun and Lee, Yoonsang},
  journal={Research in the Mathematical Sciences},
  volume={13},
  number={2},
  pages={47},
  year={2026},
  publisher={Springer}
}

@article{chen2024adaptive,
  title={Adaptive trajectories sampling for solving PDEs with deep learning methods},
  author={Chen, Xingyu and Cen, Jianhuan and Zou, Qingsong},
  journal={Applied Mathematics and Computation},
  volume={481},
  pages={128928},
  year={2024},
  publisher={Elsevier}
}

@article{gao2023failure,
  title={Failure-informed adaptive sampling for PINNs},
  author={Gao, Zhiwei and Yan, Liang and Zhou, Tao},
  journal={SIAM Journal on Scientific Computing},
  volume={45},
  number={4},
  pages={A1971--A1994},
  year={2023},
  publisher={SIAM}
}

@article{gao2024failure,
  title={Failure-informed adaptive sampling for PINNs, part II: combining with re-sampling and subset simulation},
  author={Gao, Zhiwei and Tang, Tao and Yan, Liang and Zhou, Tao},
  journal={Communications on Applied Mathematics and Computation},
  volume={6},
  number={3},
  pages={1720--1741},
  year={2024},
  publisher={Springer}
}

@article{tang2023pinns,
  title={DAS-PINNs: A deep adaptive sampling method for solving high-dimensional partial differential equations},
  author={Tang, Kejun and Wan, Xiaoliang and Yang, Chao},
  journal={Journal of Computational Physics},
  volume={476},
  pages={111868},
  year={2023},
  publisher={Elsevier}
}

@article{wu2023comprehensive,
  title={A comprehensive study of non-adaptive and residual-based adaptive sampling for physics-informed neural networks},
  author={Wu, Chenxi and Zhu, Min and Tan, Qinyang and Kartha, Yadhu and Lu, Lu},
  journal={Computer Methods in Applied Mechanics and Engineering},
  volume={403},
  pages={115671},
  year={2023},
  publisher={Elsevier}
}

@article{daw2022mitigating,
  title={Mitigating propagation failures in physics-informed neural networks using retain-resample-release (R3) sampling},
  author={Daw, Arka and Bu, Jie and Wang, Sifan and Perdikaris, Paris and Karpatne, Anuj},
  journal={arXiv preprint arXiv:2207.02338},
  year={2022}
}

@article{jeong2026mitigating,
  title={Mitigating Instability in High Residual Adaptive Sampling for PINNs via Langevin Dynamics},
  author={Jeong, Minseok and Seo, Giup and Hwang, Euiseok},
  journal={Advances in Neural Information Processing Systems},
  volume={38},
  pages={121574--121620},
  year={2026}
}

@article{gao2023active,
  title={Active learning based sampling for high-dimensional nonlinear partial differential equations},
  author={Gao, Wenhan and Wang, Chunmei},
  journal={Journal of Computational Physics},
  volume={475},
  pages={111848},
  year={2023},
  publisher={Elsevier}
}

@article{sirignano2018dgm,
  title={DGM: A deep learning algorithm for solving partial differential equations},
  author={Sirignano, Justin and Spiliopoulos, Konstantinos},
  journal={Journal of computational physics},
  volume={375},
  pages={1339--1364},
  year={2018},
  publisher={Elsevier}
}

@incollection{raissi2024forward,
  title={Forward--backward stochastic neural networks: deep learning of high-dimensional partial differential equations},
  author={Raissi, Maziar},
  booktitle={Peter Carr Gedenkschrift: Research Advances in Mathematical Finance},
  pages={637--655},
  year={2024},
  publisher={World Scientific}
}

@article{jiao2024gaussian,
  title={A Gaussian mixture distribution-based adaptive sampling method for physics-informed neural networks},
  author={Jiao, Yuling and Li, Di and Lu, Xiliang and Yang, Jerry Zhijian and Yuan, Cheng},
  journal={Engineering Applications of Artificial Intelligence},
  volume={135},
  pages={108770},
  year={2024},
  publisher={Elsevier}
}

@inproceedings{lau2024pinnacle,
  title={PINNACLE: PINN adaptive collocation and experimental points selection},
  author={Lau, Gregory Kang Ruey and Hemachandra, Apivich and Ng, See-Kiong and Low, Bryan Kian Hsiang},
  booktitle={International Conference on Learning Representations},
  volume={2024},
  pages={14443--14478},
  year={2024}
}

@article{hou2023enhancing,
  title={Enhancing PINNs for solving PDEs via adaptive collocation point movement and adaptive loss weighting},
  author={Hou, Jie and Li, Ying and Ying, Shihui},
  journal={Nonlinear Dynamics},
  volume={111},
  number={16},
  pages={15233--15261},
  year={2023},
  publisher={Springer}
}

@article{nabian2021efficient,
  title={Efficient training of physics-informed neural networks via importance sampling},
  author={Nabian, Mohammad Amin and Gladstone, Rini Jasmine and Meidani, Hadi},
  journal={Computer-Aided Civil and Infrastructure Engineering},
  volume={36},
  number={8},
  pages={962--977},
  year={2021},
  publisher={Wiley Online Library}
}

@inproceedings{toloubidokhti2024dats,
  title={Dats: Difficulty-aware task sampler for meta-learning physics-informed neural networks},
  author={Toloubidokhti, Maryam and Ye, Yubo and Missel, Ryan and Jiang, Xiajun and Kumar, Nilesh and Shrestha, Ruby and Wang, Linwei},
  booktitle={International Conference on Learning Representations},
  volume={2024},
  pages={19897--19917},
  year={2024}
}

@article{wang20222,
  title={Is $ L^{2}$ Physics Informed Loss Always Suitable for Training Physics Informed Neural Network?},
  author={Wang, Chuwei and Li, Shanda and He, Di and Wang, Liwei},
  journal={Advances in Neural Information Processing Systems},
  volume={35},
  pages={8278--8290},
  year={2022}
}

@article{zeng2022adaptive,
  title={Adaptive deep neural networks methods for high-dimensional partial differential equations},
  author={Zeng, Shaojie and Zhang, Zong and Zou, Qingsong},
  journal={Journal of Computational Physics},
  volume={463},
  pages={111232},
  year={2022},
  publisher={Elsevier}
}

@article{kovachki2023neural,
  title={Neural operator: Learning maps between function spaces with applications to pdes},
  author={Kovachki, Nikola and Li, Zongyi and Liu, Burigede and Azizzadenesheli, Kamyar and Bhattacharya, Kaushik and Stuart, Andrew and Anandkumar, Anima},
  journal={Journal of Machine Learning Research},
  volume={24},
  number={89},
  pages={1--97},
  year={2023}
}

@article{li2020fourier,
  title={Fourier neural operator for parametric partial differential equations},
  author={Li, Zongyi and Kovachki, Nikola and Azizzadenesheli, Kamyar and Liu, Burigede and Bhattacharya, Kaushik and Stuart, Andrew and Anandkumar, Anima},
  journal={arXiv preprint arXiv:2010.08895},
  year={2020}
}

@article{lu2019deeponet,
  title={Deeponet: Learning nonlinear operators for identifying differential equations based on the universal approximation theorem of operators},
  author={Lu, Lu and Jin, Pengzhan and Karniadakis, George Em},
  journal={arXiv preprint arXiv:1910.03193},
  year={2019}
}
}

\clearpage
\appendix

\section{Relation between DFLM and Strong PDE Residuals}\label{Appendix: Learning priority}
The pointwise discrepancy in the DFLM loss provides a derivative-free measure of the failure of the martingale relation in Section~\ref{sec:prelim}.
In the DFLM update, the target in equation~\eqref{eq:empirical_target} is constructed from the previous network iterate, whereas the updated network value uses the current iterate.
To clarify its role as an adaptive sampling score, we examine its local relation to the strong-form PDE residual.
This appendix relates the corresponding expectation-based discrepancy to the strong PDE residual and quantifies the contribution of the network update.

Write $u_n=u(\cdot;\theta_n)$ and define
\begin{equation}\label{eq:pde_operator}
\mathcal{F}[v](x):=\frac12\Delta v(x)
+V(x,v(x))\cdot\nabla_xv(x)-G(x,v(x)).
\end{equation}
We use the process $q$ and the walker dynamics defined in equations~\eqref{eq:stochastic_q} and~\eqref{eq:walker_sdes}.
Whenever $q$ is evaluated with $u_{n-1}$, the walker dynamics also use $u_{n-1}$.
For brevity, write $\mathbb{E}_x[\cdot]=\mathbb{E}[\cdot\mid X_0=x]$ and $\mathbb{P}_x(\cdot)=\mathbb{P}(\cdot\mid X_0=x)$.
The target uses the boundary treatment described in the main text.

\begin{proposition}\label{prop:target_lag}
Fix an iteration $n\ge1$ and an interior point $x\in\Omega$.
Suppose that $u_{n-1}\in C^2(U)$ for an open set $U\subset\Omega$ containing $\overline{B_\rho(x)}$ for some $\rho>0$.
Assume that $V(\cdot,u_{n-1}(\cdot))$ is locally Lipschitz on $U$, $G(\cdot,u_{n-1}(\cdot))$ is continuous there, and $\mathcal{F}[u_{n-1}]$ is Lipschitz on $\overline{B_\rho(x)}$.
Suppose also that the walker and target are well defined and, for some $t_0>0$,
\[
\sup_{0<t\le t_0}\mathbb{E}_x\!\left[
|q(t;u_{n-1},x,\{X_s\})|^2\right]<\infty.
\]
Assume, in addition, that the pointwise update estimate from Theorem~2 of \cite{han2026analysis} holds for the update from $u_{n-1}$ to $u_n$ for all sufficiently small $\Delta t$.
Then, as $\Delta t\downarrow0$,
\begin{equation}\label{eq:appendix_lag_expansion}
\begin{aligned}
u_n(x)-\mathbb{E}_x\!\left[q(\Delta t;u_{n-1},x,\{X_s\})\right]
={}&u_n(x)-u_{n-1}(x)\\
&-\Delta t\,\mathcal{F}[u_{n-1}](x)
+O((\Delta t)^{3/2}).
\end{aligned}
\end{equation}
Moreover, there is a constant $C_{n-1,x}<\infty$, independent of $\Delta t$, such that, for sufficiently small $\Delta t$,
\begin{equation}\label{eq:appendix_lag_bound}
\begin{aligned}
&\Bigl|
  \bigl|u_n(x)-\mathbb{E}_x\!\left[
    q(\Delta t;u_{n-1},x,\{X_s\})\right]\bigr|
  -\Delta t\,|\mathcal{F}[u_{n-1}](x)|
\Bigr|\\
&\qquad\le |\nabla_xu_{n-1}(x)|
\bigl(C_1\sqrt{\Delta t}
+C_2|V(x,u_{n-1}(x))|\Delta t\bigr)\\
&\qquad\quad+|G(x,u_{n-1}(x))|\Delta t
+C_{n-1,x}(\Delta t)^{3/2},
\end{aligned}
\end{equation}
where $C_1=k\sqrt{2/\pi}$ and $C_2=k$.
\end{proposition}

\begin{proof}
We first relate the expectation target to the strong PDE residual with $u_{n-1}$ held fixed.
Let $\tau_\rho:=\inf\{s\ge0:X_s\notin B_\rho(x)\}$ denote the first exit time from $B_{\rho}(x)$.
For the stopped process, we use the target
\begin{align}
    q(t\wedge\tau_\rho;u_{n-1},x,\{X_s\}) :=u_{n-1}(X_{t\wedge\tau_\rho})-
    \int_0^{t\wedge\tau_\rho}
G(X_s,u_{n-1}(X_s))\,ds.
\end{align}
Applying It\^o's formula to the stopped process gives
\begin{equation}\label{eq:appendix_stopped_fk}
\begin{aligned}
u_{n-1}(X_{t\wedge\tau_\rho})-u_{n-1}(x)
={}&\int_0^{t\wedge\tau_\rho}
\bigl(G(X_s,u_{n-1}(X_s))+\mathcal{F}[u_{n-1}](X_s)\bigr)\,ds\\
&+\int_0^{t\wedge\tau_\rho}\nabla_xu_{n-1}(X_s)\cdot dW_s.
\end{aligned}
\end{equation}
Since $\nabla_xu_{n-1}$ is bounded on the closed ball, the stopped stochastic integral has zero expectation.
Subtracting the integral involving $G$ and taking expectations therefore yields
\begin{equation}\label{eq:appendix_stopped_defect}
\mathbb{E}_x\!\left[q(t\wedge\tau_\rho;u_{n-1},x,\{X_s\})\right]-u_{n-1}(x)
=\mathbb{E}_x\!\left[
\int_0^{t\wedge\tau_\rho}\mathcal{F}[u_{n-1}](X_s)\,ds\right].
\end{equation}

Let $B>0$ be an upper bound for $|V(\cdot,u_{n-1}(\cdot))|$ on $\overline{B_\rho(x)}$, let $L>0$ be a Lipschitz constant for $\mathcal{F}[u_{n-1}]$ on this ball.
The stopped SDE and It\^o isometry imply
\[
\mathbb{E}_x[|X_{s\wedge\tau_\rho}-x|]
\le Bs+\bigl(\mathbb{E}_x[|W_{s\wedge\tau_\rho}|^2]\bigr)^{1/2}
\le Bs+\sqrt{ks}.
\]
Using the Lipschitz continuity of $\mathcal{F}[u_{n-1}]$ and separating the contribution from paths exiting exiting $B_{\rho}(x)$, we obtain
\begin{equation}\label{eq:appendix_local_remainder}
\begin{aligned}
&\left|\mathbb{E}_x\!\left[
\int_0^{t\wedge\tau_\rho}\mathcal{F}[u_{n-1}](X_s)\,ds\right]
-t\,\mathcal{F}[u_{n-1}](x)\right|\\
&\quad\le L\int_0^t
\mathbb{E}_x[\mathbf{1}_{\{s<\tau_\rho\}}|X_s-x|]\,ds
+|\mathcal{F}[u_{n-1}](x)|t\,\mathbb{P}_x(\tau_\rho\le t)\\
&\quad\le\frac{LB}{2}t^2+\frac{2L\sqrt{k}}{3}t^{3/2}
+|\mathcal{F}[u_{n-1}](x)|t\,\mathbb{P}_x(\tau_\rho\le t).
\end{aligned}
\end{equation}
For $Bt\le\rho/2$, an exit by time $t$ requires $\sup_{s\le t}|W_s|\ge\rho/2$.
A Brownian maximal estimate thus gives
\[
\mathbb{P}_x(\tau_\rho\le t)\le C e^{-c/t}
\]
for some constants $C,c>0$.
The right-hand side of~\eqref{eq:appendix_local_remainder} is therefore $O(t^{3/2})$.

The full and locally stopped $q$-processes agree on $\{\tau_\rho>t\}$.
The locally stopped expression is bounded for $0<t\le t_0$, since both $u_{n-1}$ and $G(\cdot,u_{n-1}(\cdot))$ are bounded on the closed ball.
By the assumed second-moment and the Cauchy--Schwartz inequality, for a possibly different constant $C>0$,
\begin{align*}
&\left|\mathbb{E}_x\!\left[
q(t;u_{n-1},x,\{X_s\})
-q(t\wedge\tau_\rho;u_{n-1},x,\{X_s\})\right]\right|\\
&\qquad\le C\,\mathbb{P}_x(\tau_\rho\le t)^{1/2}
=o(t^{3/2}).
\end{align*}
Combining these estimates with~\eqref{eq:appendix_stopped_defect} and setting $t=\Delta t$ gives
\begin{equation}\label{eq:martingale_pde_relation}
\mathbb{E}_x\!\left[q(\Delta t;u_{n-1},x,\{X_s\})\right]-u_{n-1}(x)
=\Delta t\,\mathcal{F}[u_{n-1}](x)+O((\Delta t)^{3/2}).
\end{equation}
In particular, the reverse triangle inequality yields
\begin{equation}\label{eq:residual_is_pde_residual}
\Bigl|
\bigl|u_{n-1}(x)-\mathbb{E}_x\!\left[
q(\Delta t;u_{n-1},x,\{X_s\})\right]\bigr|
-\Delta t\,|\mathcal{F}[u_{n-1}](x)|
\Bigr|
\le C_{n-1,x}(\Delta t)^{3/2}.
\end{equation}

Adding and subtracting $u_{n-1}(x)$ in the discrepancy with $u_n(x)$ and using~\eqref{eq:martingale_pde_relation} proves~\eqref{eq:appendix_lag_expansion}.
Another application of the reverse triangle inequality, together with~\eqref{eq:residual_is_pde_residual}, gives
\begin{equation}\label{eq:appendix_lag_update_bound}
\begin{aligned}
&\Bigl|
\bigl|u_n(x)-\mathbb{E}_x\!\left[
q(\Delta t;u_{n-1},x,\{X_s\})\right]\bigr|
-\Delta t\,|\mathcal{F}[u_{n-1}](x)|
\Bigr|\\
&\qquad\le |u_n(x)-u_{n-1}(x)|
+C_{n-1,x}(\Delta t)^{3/2}.
\end{aligned}
\end{equation}

To bound $|u_{n}(x)-u_{n-1}(x)|$ in~\eqref{eq:appendix_lag_update_bound}, we invoke the pointwise estimate from Theorem~2 of \cite{han2026analysis}, with the iteration index shifted by one:
\begin{equation}\label{eq:appendix_iterate_change}
\begin{aligned}
|u_n(x)-u_{n-1}(x)|
\le{}&|\nabla_xu_{n-1}(x)|
\bigl(C_1\sqrt{\Delta t}
+C_2|V(x,u_{n-1}(x))|\Delta t\bigr)\\
&+|G(x,u_{n-1}(x))|\Delta t,
\end{aligned}
\end{equation}
where $C_1=k\sqrt{2/\pi}$ and $C_2=k$.
This estimate is reported within the local approximation of the DFLM iteration analyzed there; its validity for the update under consideration is an explicit assumption here.
Substituting~\eqref{eq:appendix_iterate_change} into~\eqref{eq:appendix_lag_update_bound} proves~\eqref{eq:appendix_lag_bound}.
\end{proof}

Proposition~\ref{prop:target_lag} identifies two contributions to the expectation-based DFLM discrepancy: the strong PDE residual and the change between consecutive network iterates.
For the same-network target, \eqref{eq:residual_is_pde_residual} shows that the discrepancy divided by $\Delta t$ approximates the magnitude of the strong PDE residual with an $O(\sqrt{\Delta t})$ error.

For the one-step bootstrapped target used in DFLM, the network update introduces an additional term.
Since the estimate \eqref{eq:appendix_lag_bound} contains an $O(\sqrt{\Delta t})$ contribution from this update, it does not by itself establish asymptotic proportionality between the bootstrapped discrepancy and the strong PDE residual.
The proposition thus provides a local theoretical motivation for using the martingale discrepancy as a derivative-free adaptive score, while distinguishing it from an exact measure of the strong PDE residual.

\section{More Experiment Results} \label{Appendix: More Experiment Results}

\begin{table*}[t]
\centering
\small

\setlength{\tabcolsep}{6pt}
\renewcommand{\arraystretch}{1.15}
\begin{tabularx}{\textwidth}{
    >{\raggedright\arraybackslash}X
    >{\centering\arraybackslash}p{0.10\textwidth}
    >{\centering\arraybackslash}p{0.08\textwidth}
    >{\centering\arraybackslash}p{0.24\textwidth}
}
\toprule
\textbf{Setting}
& $\Delta t_C$
& $\gamma$
& Relative $L^2$ error (\%) \\
\midrule

Endpoint: $\gamma=0$ (uniform resampling)
& --
& $0$
& $4.7758 \pm 1.8692$ \\

\midrule

\multirow{3}{=}{SRD w/o candidate diffusion}
& \multirow{3}{*}{--}
& $0.1$
& $2.4749 \pm 0.4051$ \\
&
& $0.3$
& $2.7397 \pm 0.5008$ \\
&
& $0.5$
& $2.9463 \pm 0.6080$ \\

\midrule

\multirow{12}{=}{SRD w/o post-move screening}
& \multirow{3}{*}{$10^{-4}$}
& $0.1$
& $5.1949 \pm 0.6116$ \\
&
& $0.3$
& $4.9477 \pm 0.9025$ \\
&
& $0.5$
& $6.8829 \pm 1.3018$ \\

\cmidrule(lr){2-4}

& \multirow{3}{*}{$10^{-3}$}
& $0.1$
& $5.2773 \pm 1.4171$ \\
&
& $0.3$
& $4.3547 \pm 1.2158$ \\
&
& $0.5$
& $5.0103 \pm 1.0991$ \\

\cmidrule(lr){2-4}

& \multirow{3}{*}{$10^{-2}$}
& $0.1$
& $5.3315 \pm 0.8162$ \\
&
& $0.3$
& $4.3768 \pm 0.7773$ \\
&
& $0.5$
& $5.4387 \pm 0.9171$ \\

\cmidrule(lr){2-4}

& \multirow{3}{*}{$10^{-1}$}
& $0.1$
& $5.6285 \pm 0.5026$ \\
&
& $0.3$
& $5.6393 \pm 0.8626$ \\
&
& $0.5$
& $5.0678 \pm 1.3258$ \\

\midrule

\multirow{4}{=}{Endpoint: $\gamma=1$ (no uniform resampling)}
& $10^{-4}$
& $1$
& $2.5063 \pm 0.4114$ \\
& $10^{-3}$
& $1$
& $3.0013 \pm 0.3268$ \\
& $10^{-2}$
& $1$
& $3.5181 \pm 0.9818$ \\
& $10^{-1}$
& $1$
& $9.5962 \pm 3.2578$ \\

\midrule

\multirow{12}{=}{\textbf{SRD (full)}}
& \multirow{3}{*}{$10^{-4}$}
& $0.1$
& $3.1558 \pm 0.2761$ \\
&
& $0.3$
& $2.6093 \pm 0.4037$ \\
&
& $0.5$
& $\bm{2.2288 \pm 0.3805}$ \\

\cmidrule(lr){2-4}

& \multirow{3}{*}{$10^{-3}$}
& $0.1$
& $3.1680 \pm 0.6452$ \\
&
& $0.3$
& $2.9044 \pm 1.0630$ \\
&
& $0.5$
& $2.6705 \pm 0.4405$ \\

\cmidrule(lr){2-4}

& \multirow{3}{*}{$10^{-2}$}
& $0.1$
& $3.6047 \pm 0.9198$ \\
&
& $0.3$
& $3.3578 \pm 0.4354$ \\
&
& $0.5$
& $3.2796 \pm 0.5645$ \\

\cmidrule(lr){2-4}

& \multirow{3}{*}{$10^{-1}$}
& $0.1$
& $3.8086 \pm 0.2376$ \\
&
& $0.3$
& $3.9043 \pm 0.6199$ \\
&
& $0.5$
& $4.5226 \pm 1.3116$ \\

\bottomrule
\end{tabularx}
\caption{
Peak problem with $N_c=500$: mean relative $L^2$ error in percent
($\pm$ standard deviation) over $5$ independent runs for all tested
hyperparameter configurations.
The two ablation settings remove candidate diffusion and post-move
screening, respectively, from the full SRD procedure.
The cases $\gamma=0$ and $\gamma=1$ denote the endpoint settings
corresponding to uniform resampling and no explicit uniform resampling,
respectively.
For the no-screening ablation, the $\gamma=1$ endpoint, and full SRD,
$\Delta t_C$ is varied over the prescribed grid, whereas $\Delta t_C$
is inactive for the $\gamma=0$ endpoint and the no-candidate-exploration
ablation.
The lowest mean error among all reported configurations is highlighted
in bold.
}
\label{table:peak_all_hyperparameters_nc500}

\end{table*}

\begin{table*}[t]
\centering
\small
\setlength{\tabcolsep}{6pt}

\renewcommand{\arraystretch}{1.15}

\begin{tabularx}{\textwidth}{
    >{\raggedright\arraybackslash}X
    >{\centering\arraybackslash}p{0.10\textwidth}
    >{\centering\arraybackslash}p{0.08\textwidth}
    >{\centering\arraybackslash}p{0.24\textwidth}
}
\toprule
\textbf{Setting}
& $\Delta t_C$
& $\gamma$
& Relative $L^2$ error (\%) \\
\midrule

Endpoint: $\gamma=0$ (uniform resampling)
& --
& $0$
& $2.1804 \pm 0.3255$ \\

\midrule

\multirow{3}{=}{SRD w/o candidate diffusion}
& \multirow{3}{*}{--}
& $0.1$
& $6.2639 \pm 3.9758$ \\
&
& $0.3$
& $41.2078 \pm 2.2751$ \\
&
& $0.5$
& $53.8813 \pm 1.6165$ \\

\midrule

\multirow{12}{=}{SRD w/o post-move screening}
& \multirow{3}{*}{$10^{-4}$}
& $0.1$
& $2.0927 \pm 0.1419$ \\
&
& $0.3$
& $2.2316 \pm 0.1077$ \\
&
& $0.5$
& $2.1031 \pm 0.2032$ \\

\cmidrule(lr){2-4}

& \multirow{3}{*}{$10^{-3}$}
& $0.1$
& $1.9692 \pm 0.0759$ \\
&
& $0.3$
& $2.1446 \pm 0.1849$ \\
&
& $0.5$
& $2.0986 \pm 0.1944$ \\

\cmidrule(lr){2-4}

& \multirow{3}{*}{$10^{-2}$}
& $0.1$
& $2.0918 \pm 0.1650$ \\
&
& $0.3$
& $1.9661 \pm 0.0720$ \\
&
& $0.5$
& $1.9800 \pm 0.1786$ \\

\cmidrule(lr){2-4}

& \multirow{3}{*}{$10^{-1}$}
& $0.1$
& $2.0994 \pm 0.1374$ \\
&
& $0.3$
& $2.1425 \pm 0.1508$ \\
&
& $0.5$
& $2.1143 \pm 0.3375$ \\

\midrule

\multirow{4}{=}{Endpoint: $\gamma=1$ (no uniform resampling)}
& $10^{-4}$
& $1$
& $2.0095 \pm 0.4879$ \\
& $10^{-3}$
& $1$
& $2.0033 \pm 0.0747$ \\
& $10^{-2}$
& $1$
& $2.0592 \pm 0.1674$ \\
& $10^{-1}$
& $1$
& $1.9488 \pm 0.1062$ \\

\midrule

\multirow{12}{=}{\textbf{SRD (full)}}
& \multirow{3}{*}{$10^{-4}$}
& $0.1$
& $1.9419 \pm 0.1485$ \\
&
& $0.3$
& $1.8588 \pm 0.1733$ \\
&
& $0.5$
& $\bm{1.7541 \pm 0.0937}$ \\

\cmidrule(lr){2-4}

& \multirow{3}{*}{$10^{-3}$}
& $0.1$
& $2.0010 \pm 0.1472$ \\
&
& $0.3$
& $2.0178 \pm 0.0453$ \\
&
& $0.5$
& $1.9793 \pm 0.1027$ \\

\cmidrule(lr){2-4}

& \multirow{3}{*}{$10^{-2}$}
& $0.1$
& $1.9378 \pm 0.1568$ \\
&
& $0.3$
& $2.0837 \pm 0.0244$ \\
&
& $0.5$
& $2.0464 \pm 0.1348$ \\

\cmidrule(lr){2-4}

& \multirow{3}{*}{$10^{-1}$}
& $0.1$
& $2.0829 \pm 0.2169$ \\
&
& $0.3$
& $2.1049 \pm 0.0884$ \\
&
& $0.5$
& $2.2042 \pm 0.1584$ \\

\bottomrule
\end{tabularx}
\caption{
Interface problem with $N_c=500$: mean relative $L^2$ error in percent
($\pm$ standard deviation) over $5$ independent runs for all tested
hyperparameter configurations.
The two ablation settings remove candidate diffusion and post-move
screening, respectively, from the full SRD procedure.
The cases $\gamma=0$ and $\gamma=1$ denote the endpoint settings
corresponding to uniform resampling and no explicit uniform resampling,
respectively.
For the no-screening ablation, the $\gamma=1$ endpoint, and full SRD,
$\Delta t_C$ is varied over the prescribed grid, whereas $\Delta t_C$
is inactive for the $\gamma=0$ endpoint and the no-candidate-exploration
ablation.
The lowest mean error among all reported configurations is highlighted
in bold.
}
\label{table:interface_all_hyperparameters_nc500}

\end{table*}

\clearpage

\end{document}